\documentclass[11pt,a4paper]{article}
\usepackage[T1]{fontenc}
\usepackage{lmodern,amsmath,amssymb,amsthm}
\usepackage[margin=27mm]{geometry}
\usepackage{enumitem}
\usepackage[hyperfootnotes=false,colorlinks=true,linkcolor=blue,citecolor=blue,urlcolor=blue]{hyperref}
\newtheorem{theorem}{Theorem}[section]
\newtheorem{proposition}[theorem]{Proposition}
\newtheorem{lemma}[theorem]{Lemma}
\newtheorem{corollary}[theorem]{Corollary}
\theoremstyle{remark}
\newtheorem{remark}[theorem]{Remark}
\numberwithin{equation}{section}
\newcommand{\R}{\mathbb R}
\newcommand{\Om}{\Omega}
\newcommand{\kap}{\kappa}
\newcommand{\bn}{\beta_{\mathrm N}}
\newcommand{\bz}{\beta_0}
\newcommand{\norm}[1]{\lVert#1\rVert}
\newcommand{\ip}[2]{\langle #1,#2\rangle}
\let\originalthebibliography\thebibliography
\renewcommand{\thebibliography}[1]{\originalthebibliography{#1}\setlength{\itemsep}{2pt}\setlength{\parsep}{1pt}}
\begin{document}
\title{Extremal parameters and positive solutions to a critical Kirchhoff equation with a logarithmic term}
\author{Yuzhu Han\\[5pt]
\small School of Mathematics, Jilin University, Changchun 130012, P.R. China}

\date{}
\maketitle
\medskip

\begingroup
\renewcommand{\thefootnote}{}
\footnotetext{Corresponding author. Yuzhu Han, \href{mailto:yzhan@jlu.edu.cn}{yzhan@jlu.edu.cn}.\\Supported
by the National Key Research and Development Program of China (grant no. 2020YFA0714101).}
\endgroup

{\bf Abstract}
In this paper, we study a critical Kirchhoff equation with a logarithmic term subject to the homogeneous
Dirichlet boundary condition in a bounded smooth domain $\Omega\subset\R^4$. Let $b>0$ be the stiffness
parameter and let $\kappa=S^{-2}$, where $S$ is the best Sobolev constant. For all sufficiently small $b>0$,
we obtain a positive mountain pass solution which is uniformly bounded in $H_0^1(\Omega)$. As $b\to0^+$,
these solutions converge, up to subsequences, to positive ground states of the corresponding semilinear
problem. We prove that every such limit minimizes the Dirichlet integral among all positive ground states
and derive a first-order expansion of the mountain pass level. For $b\ge\kappa$, we establish the coercivity
of the energy functional and the Palais--Smale condition at every finite level. We then introduce two
extremal parameters by means of nonlinear Rayleigh quotients; one is the zero-energy threshold and the other is the
Nehari threshold. If the zero-energy threshold exceeds $\kappa$,
we obtain two positive solutions for $b$ in an interval containing both $\kappa$ and this threshold. One is
a local or global minimizer and the other is a mountain pass solution of higher energy. Under the same
assumption, the largest parameter admitting a nonzero solution lies strictly between the zero-energy and
Nehari thresholds.

\noindent\textbf{Keywords:} Kirchhoff equation, critical Sobolev exponent, logarithmic nonlinearity,
extremal parameter, mountain pass solution.

\medskip
\noindent\textbf{2020 Mathematics Subject Classification:} 35J20, 35B33, 35J60.

\section{Introduction and main results}\label{sec:intro}

In this paper, we consider the following critical Kirchhoff problem with a logarithmic nonlinearity
\begin{equation}\label{eq:problem}
\begin{cases}
-\displaystyle\left(1+b\int_\Om|\nabla u|^2{\rm d}x\right)\Delta u
=u\ln|u|+|u|^2u,&x\in\Om,\\[3pt]
u=0,&x\in\partial\Om,
\end{cases}
\end{equation}
where $\Om\subset\R^4$ is a bounded domain with smooth boundary $\partial\Omega$ and $b>0$ is the
stiffness parameter. We set $s\ln|s|=0$ at $s=0$.

For Kirchhoff equations with a subcritical power nonlinearity, Silva \cite{Silva} studied how the number and
the energy of positive solutions depend on the stiffness parameter. By means of fibering maps, he introduced
two extremal parameters, one related to the sign of the minimum energy and the other to the nonemptiness of
the Nehari set. He obtained a minimizer and a mountain pass solution in suitable ranges of the parameter.
For problems with critical growth, an additional difficulty is the lack of compactness of the Sobolev
embedding. Faraci and Silva \cite{FS} studied this question for a Kirchhoff--Br\'ezis--Nirenberg problem in
dimensions greater than four. In dimension three, Wang and Fan \cite{WF} used the Nehari manifold method and
a truncation argument to study a Kirchhoff equation with a weighted logarithmic term.

For semilinear elliptic equations with critical growth and a logarithmic perturbation, Deng, He, Pan and
Zhong \cite{DHPZ} obtained a positive ground state of mountain pass type in dimensions $N\ge4$ when the
coefficient of the logarithmic term is positive and the coefficient of the linear term is arbitrary. We
shall use their estimate along a suitable path in dimension four. When the logarithmic coefficient is
negative, Zhang and Han \cite{ZHmp} constructed a path through a local minimizer by using a truncated
Sobolev extremal and obtained a positive mountain pass solution under suitable assumptions on the
parameters. For related results on critical elliptic systems with logarithmic terms, we refer the reader to
\cite{HLSZ,HLZ}.

For critical Kirchhoff equations, the dimension and the power in the logarithmic term both play a role. In
dimension three, Li and Han \cite{LH} considered the critical quintic nonlinearity perturbed by
$\lambda|u|^{q-2}u\ln u^2$, where $4<q<6$. They obtained a nontrivial ground state for every $\lambda>0$,
including the degenerate case. In dimension four, Li, Han and Guo \cite{LHG} treated the case $2<q<4$ by
means of the monotonicity argument. Under suitable assumptions on the parameters, either the $H_0^1(\Om)$
norms of the approximate solutions tend to infinity or the sequence is bounded and the original problem has
a nontrivial weak solution. The first alternative can be excluded if the domain is strictly star-shaped.

For the logarithmic term in \eqref{eq:problem}, Han \cite{Han} studied the problem
\[
-\left(a+b\int_\Om|\nabla u|^2{\rm d}x\right)\Delta u
=\lambda u\ln u^2+u^3\quad\text{in }\Om,
\qquad u=0\quad\text{on }\partial\Om,
\]
with $a,b,\lambda>0$. For $a=1$ and $\lambda=1/2$ this is precisely \eqref{eq:problem}. In
\cite[Theorem~2.1]{Han} it was assumed that
\[
bS^2<1<2bS^2,\qquad\text{equivalently}\qquad \frac{\kappa}{2}<b<\kappa,
\]
where $S$ is defined in \eqref{eq:sobolev} and $\kappa=S^{-2}$. In addition, one of the three conditions
(A1)--(A3) in \cite{Han} was imposed. For $a=1$ and $\lambda=1/2$, condition (A3) applies when $b$ is
sufficiently close to $\kappa$ from below. Fixing $\sigma\in(bS^2,1)$ and replacing $u^3$ by $\nu u^3$, Han
applied Jeanjean's monotonicity argument to obtain a solution of the approximate problem for almost every
$\nu\in(\sigma,1]$. As $\nu\uparrow1$, either the $H_0^1(\Om)$ norms of the approximate solutions tend to
infinity or a subsequence converges to a nontrivial mountain pass solution of the original problem. On
strictly star-shaped domains, the first alternative was ruled out by a Pohozaev identity and a global
compactness argument. On general smooth bounded domains, the question of boundedness remained open in that
argument.

The sign of the logarithmic coefficient also affects the energy of solutions. For a negative coefficient,
Zhang and Han \cite{ZH} obtained a positive local minimizer of negative energy for a four-dimensional
critical Kirchhoff problem and proved that it is a ground state under additional assumptions. For
$bS^2\ge1$, an arbitrary linear coefficient and a negative logarithmic coefficient, Zhang and Han
\cite{ZHmulti} also obtained a sequence of solutions converging to zero in $H_0^1(\Om)$. In
\eqref{eq:problem} the logarithmic coefficient is positive, and this construction of small solutions no
longer applies.

Motivated by \cite{FS,Han,Silva}, we study the existence, multiplicity and nonexistence of solutions to
\eqref{eq:problem} as $b$ varies. In dimension four, the Kirchhoff term and the critical term in the energy
are both homogeneous of degree four. The sum of their contributions to the energy is bounded below by
$(b-\kappa)\|\nabla u\|_2^4/4$. At $b=\kappa$ this estimate alone is insufficient to control the logarithmic
integral. For $b<\kappa$ the energy is unbounded from below. We are thus led to ask for which values of $b$
one can still find a local minimizer and a mountain pass solution, and what happens to the latter as
$b\to0^+$.

To this end, we define $\bz^*$ and $\bn^*$ as the suprema of the nonlinear Rayleigh quotients associated
with the zero-energy and Nehari identities, respectively. The first determines whether the energy takes
negative values. The second is an upper bound for all $b$ for which \eqref{eq:problem} admits a nonzero
solution.

For $b>\kap$, coercivity follows directly from the Sobolev inequality. At $b=\kap$, we use the remainder
term in the Sobolev inequality of Br\'ezis and Lieb \cite{BLrem} to estimate the logarithmic integral. By
splitting the energy and testing the derivative against the difference between a sequence and its weak
limit, we prove weak lower semicontinuity and the Palais--Smale condition for $b\ge\kap$.

Suppose that $\bz^*>\kap$. For $\kap\le b<\bz^*$, direct minimization gives a global minimizer of negative
energy. Letting $b\uparrow\bz^*$, we obtain a nonzero minimizer of zero energy. The set of these nonnegative
minimizers is compact. For $b$ slightly above $\bz^*$, we minimize the positive-part functional in a
neighborhood of this set and compare the minimum with the energy on the boundary. In this way we obtain a
local minimizer of positive energy. In each case the mountain pass theorem provides a second solution of
higher energy.

At $b=\bn^*$, any nonzero solution would maximize the Nehari quotient. Comparing its Euler equation with the
weak formulation of \eqref{eq:problem}, we arrive at a contradiction. If $\bn^*>\kap$, uniform estimates and
compactness exclude nonzero solutions also for $b$ slightly below $\bn^*$. Under the assumption
$\bz^*>\kap$, we can therefore locate the largest parameter admitting a nonzero solution strictly between
$\bz^*$ and $\bn^*$.

For $b<\kap$ close to $\kap$, we again assume $\bz^*>\kap$. We first choose a point of negative energy for
$J_\kap$. By coercivity at $\kap$, we can enclose the segment joining zero to this point in a ball of radius
$R$ on whose boundary the energy is higher than the maximum along the segment. This property persists when
$b$ is close to $\kap$. The inequality $(\kap-b)R^2<1$ allows us to prove weak lower semicontinuity and
compactness on this ball. We minimize the energy on the ball and carry out the mountain pass deformation
inside it.

For all sufficiently small $b>0$, the argument applies to any bounded smooth domain. Since
$0<b<\kap\le\bz^*$, the energy takes negative values. We use the path constructed in \cite[Lemma~3.5]{DHPZ}
for the semilinear problem and truncate the Kirchhoff term. An estimate independent of $b$ ensures that,
from some index on, the mountain pass sequence lies in the region where the truncation has no effect. This
bound and the strict energy estimate below $S^2/4$ allow us to control the Kirchhoff term and rule out
concentration. We then identify the mountain pass level of the original functional.

Finally, to study the limit as $b\to0^+$, we estimate the mountain pass level from above along a ray through
a semilinear ground state and from below along the ray through the perturbed solution. Comparing the two
estimates, we obtain the first-order expansion of the energy and show that every limit minimizes the
Dirichlet integral among all positive ground states. No uniqueness assumption is needed.

We now introduce some notation. Denote by $\|\cdot\|_p$ the norm in $L^p(\Omega)$ for $1\leq p\leq\infty$.
Let $H=H_0^1(\Om)$ with norm $\norm{u}=\norm{\nabla u}_2$, and let $H^{-1}(\Om)$ be its dual. Set
\begin{equation}\label{eq:sobolev}
S=\inf_{u\in H\setminus\{0\}}
\frac{\displaystyle\int_\Om|\nabla u|^2{\rm d}x}
{\displaystyle\left(\int_\Om|u|^4{\rm d}x\right)^{1/2}},
\qquad \kap=S^{-2}.
\end{equation}
For $u\in H$, write
\begin{equation}\label{eq:ABCD}
{\mathcal{A}}(u)=\int_\Om|\nabla u|^2{\rm d}x,\quad
{\mathcal{B}}(u)=\int_\Om u^2{\rm d}x,\quad
{\mathcal{C}}(u)=\int_\Om u^2\ln|u|{\rm d}x,\quad
{\mathcal{D}}(u)=\int_\Om|u|^4{\rm d}x.
\end{equation}
The energy functional associated with \eqref{eq:problem} is
\begin{equation}\label{eq:energy}
J_b(u)=\frac12{\mathcal{A}}(u)+\frac b4{\mathcal{A}}(u)^2-\frac14{\mathcal{D}}(u)-\frac12{\mathcal{C}}(u)
+\frac14{\mathcal{B}}(u).
\end{equation}
We call $u\in H$ a weak solution of \eqref{eq:problem} if $J_b'(u)=0$, where $J_b'$ is given by
\eqref{eq:derivative}.

Our first two results concern the existence of a positive mountain pass solution for small $b>0$ and its
behavior as $b\to0^+$. The bound in Theorem~\ref{thm:smallb} is independent of $b$ and will be used in the
proof of Theorem~\ref{thm:limit}.

%see Theorems~\ref{thm:smallb} and~\ref{thm:limit}.
%The mountain pass value is taken over continuous paths from zero to a point of negative energy;
%the endpoint is allowed to depend on the path.

\begin{theorem}\label{thm:smallb}
Let $\Om\subset\R^4$ be a bounded smooth domain. Then there exist $b_0\in(0,\kap)$ and $R>0$, depending
only on $\Om$, such that for every $0<b<b_0$ problem \eqref{eq:problem} has a positive weak solution $v_b$
satisfying $\mathcal A(v_b)<R$ and
\begin{equation}\label{eq:smallb-main}
\begin{aligned}
&J_b(v_b)=c_b:=\inf_{\gamma\in\Gamma(J_b)}\max_{0\le t\le1}J_b(\gamma(t))>0,\\
&\Gamma(J_b)=\{\gamma\in C([0,1],H):\gamma(0)=0,\ J_b(\gamma(1))<0\}.
\end{aligned}
\end{equation}
Moreover, for every $b>0$ and every nonzero local minimizer $u_b$ of $J_b$ in $H$,
\begin{equation}\label{eq:smallb-minnorm}
b\mathcal A(u_b)=b\int_\Om|\nabla u_b|^2{\rm d}x>2e .
\end{equation}
\end{theorem}

In particular, if $b_j\downarrow0$ and $u_j$ is a nonzero local minimizer of $J_{b_j}$,
then $\norm{u_j}>\sqrt{2e/b_j}$. Whether such a family of nonzero local minimizers exists is left open here.

Setting $b=0$ in \eqref{eq:problem}, we obtain the limiting problem
\begin{equation}\label{eq:localproblem}
\begin{cases}
-\Delta u=u\ln|u|+|u|^2u,&x\in\Om,\\
u=0,&x\in\partial\Om.
\end{cases}
\end{equation}
Let $J_0$ be the functional \eqref{eq:energy} with $b=0$, and set
\begin{equation}\label{eq:localset}
\begin{aligned}
c_0&=\inf_{\gamma\in\Gamma(J_0)}\max_{t\in[0,1]}J_0(\gamma(t)),\\
\mathcal G_0&=\{v\in H:v>0\text{ in }\Om,\ J_0'(v)=0,\ J_0(v)=c_0\}.
\end{aligned}
\end{equation}
Here $\Gamma(J_0)$ is defined as in \eqref{eq:smallb-main}. A ground state is a nonzero weak solution with
least energy among all nonzero weak solutions.

\begin{theorem}\label{thm:limit}
Let $\Om$ be as in Theorem~\ref{thm:smallb}. Then $0<c_0<S^2/4$, and $\mathcal G_0$ is nonempty, compact in $H$,
and consists of positive ground states of \eqref{eq:localproblem}. Define
\begin{equation}\label{eq:groundselection}
a_*=\min_{v\in\mathcal G_0}\mathcal A(v)>0,\qquad
\mathcal G_*=\{v\in\mathcal G_0:\mathcal A(v)=a_*\}.
\end{equation}
For any family of solutions $v_b$ as in Theorem~\ref{thm:smallb} and any sequence $b_n\to0^+$, there is a
subsequence, still denoted by $b_n$, such that
\[
v_{b_n}\to v_0\text{ strongly in }H,\qquad v_0\in\mathcal G_*.
\]
As $b\to0^+$, one has
\begin{equation}\label{eq:asymptoticmain}
\begin{aligned}
c_b&=c_0+\frac b4a_*^2+o(b),&
\mathcal A(v_b)&\to a_*,\\
\operatorname{dist}_H(v_b,\mathcal G_*)&\to0,&
1+b\mathcal A(v_b)&=1+b\,a_*+o(b).
\end{aligned}
\end{equation}
If $\mathcal G_*=\{v_*\}$, then $v_b\to v_*$ strongly in $H$ as $b\to0^+$.
\end{theorem}

In particular, every subsequential limit is a positive mountain pass solution of \eqref{eq:localproblem}.
The convergence to $\mathcal G_*$ holds without a uniqueness assumption.

To state the multiplicity result for $b$ near $\kap$, we introduce two extremal parameters. For $u\ne0$, set
\begin{equation}\label{eq:betas}
\begin{aligned}
\bz(u)&=\frac{{\mathcal{D}}(u)}{{\mathcal{A}}(u)^2}
+\frac{{\mathcal{B}}(u)}{{\mathcal{A}}(u)^2}
\exp\left(\frac{2({\mathcal{C}}(u)-{\mathcal{A}}(u))}{{\mathcal{B}}(u)}-2\right),\\
\bn(u)&=\frac{{\mathcal{D}}(u)}{{\mathcal{A}}(u)^2}
+\frac{{\mathcal{B}}(u)}{2{\mathcal{A}}(u)^2}
\exp\left(\frac{2({\mathcal{C}}(u)-{\mathcal{A}}(u))}{{\mathcal{B}}(u)}-1\right),
\end{aligned}
\end{equation}
and
\begin{equation}\label{eq:extrema}
\bz^*=\sup_{u\in H\setminus\{0\}}\bz(u),\qquad
\bn^*=\sup_{u\in H\setminus\{0\}}\bn(u).
\end{equation}
We shall use the following assumption
\begin{equation}\label{eq:H}\tag{H}
\bz^*>\kap.
\end{equation}
By Proposition~\ref{prop:thresholds}, both $\bz^*$ and $\bn^*$ are finite, and \eqref{eq:H} holds if and
only if $J_\kap(u)<0$ for some $u\in H$.

\begin{theorem}\label{thm:two}
Let $\Om\subset\R^4$ be a bounded smooth domain, and assume \eqref{eq:H}. Then $\kap<\bz^*<\bn^*$, and there
exist $\delta\in(0,\kap)$ and $\varepsilon>0$, with $\bz^*+\varepsilon<\bn^*$, such that for every
\[
b\in(\kap-\delta,\bz^*+\varepsilon)
\]
problem \eqref{eq:problem} has two distinct positive weak solutions $u_b$ and $v_b$. The solution $u_b$ is a
local minimizer of $J_b$, while $v_b$ is a mountain pass critical point satisfying
\[
J_b(v_b)>\max\{J_b(u_b),0\}.
\]
The energy of $u_b$ satisfies
\[
J_b(u_b)
\begin{cases}
<0,&\kap-\delta<b<\bz^*,\\
=0,&b=\bz^*,\\
>0,&\bz^*<b<\bz^*+\varepsilon.
\end{cases}
\]
For $\kap\le b\le\bz^*$, $u_b$ is a global minimizer of $J_b$. For $\kap-\delta<b<\kap$, one has $\inf_HJ_b=-\infty$.
\end{theorem}

Assumption \eqref{eq:H} in Theorem~\ref{thm:two} does not follow from the smoothness and boundedness of
$\Om$ alone. In Proposition~\ref{prop:large} we verify \eqref{eq:H} whenever $\Om$ contains a sufficiently
large ball. At $b=\kap$, the global minimizer $u_b$ has negative energy and hence has least energy among all
nonzero weak solutions.

Theorem~\ref{thm:smallb} holds on every bounded smooth domain. We make no assertion about the relative sizes
of $b_0$ and $\kap-\delta$. Throughout the paper, $v_b$ denotes a mountain pass solution and $u_b$ a local
or global minimizer. The solutions are chosen separately in the parameter ranges of the respective theorems.
Local minimality is understood in the $H_0^1$ topology.

We next consider nonexistence for $b$ near and above the Nehari threshold.
\begin{theorem}\label{thm:nonexist}
Let $\Om\subset\R^4$ be a bounded smooth domain. Problem \eqref{eq:problem} has no nonzero weak solution for $b\ge\bn^*$.
If $\bn^*>\kap$, then there exists $\eta>0$, with $\bn^*-\eta>\kap$, such that it has no nonzero weak solution for any
$b\in(\bn^*-\eta,\infty)$.
\end{theorem}

Under \eqref{eq:H}, the supremum of the parameters $b>\kap$ for which a nonzero solution exists is attained
and lies strictly between $\bz^*$ and $\bn^*$, as we shall prove in Corollary~\ref{cor:actual}. For the
homogeneous power problem, Silva \cite[Theorem~1.1]{Silva} obtained a positive solution at the Nehari
threshold itself.

\begin{remark}\label{rem:Han-comparison}
For $a=1$ and $\lambda=1/2$, we compare our results with those of \cite{Han}.
\begin{enumerate}[label=\textup{(\roman*)},leftmargin=*,itemsep=3pt]
\item By Theorem~\ref{thm:smallb}, for every $0<b<b_0$ there exists a positive mountain pass solution on any
bounded connected smooth domain, with a bound independent of $b$. In particular, this applies for
$0<b<\min\{b_0,\kappa/2\}$, a range excluded by the assumption $b>\kappa/2$ in \cite{Han}. By
Theorem~\ref{thm:limit}, every limit along a subsequence is a positive semilinear ground state with least
Dirichlet integral. Moreover,
\[
c_b=c_0+\frac b4a_*^2+o(b).
\]
\item Under \eqref{eq:H}, Theorem~\ref{thm:two} gives two distinct positive solutions for
\[
\kappa-\delta<b<\beta_0^*+\varepsilon,
\]
an interval containing $b=\kappa$ and extending to the right of $\kappa$. We determine the sign of the
energy of the minimizer on either side of $\beta_0^*$ and prove that the mountain pass solution has higher
energy. The argument applies to bounded smooth domains satisfying \eqref{eq:H}, without the assumption of
strict star-shapedness used in \cite[Theorem~2.1]{Han} to exclude blow-up.
\item By Lemmas~\ref{lem:endpoint}--\ref{lem:ps}, $J_b$ is coercive and satisfies the Palais--Smale
condition at every finite level for $b\ge\kappa$. Under \eqref{eq:H}, we deduce from
Theorem~\ref{thm:nonexist} and Corollary~\ref{cor:actual} that the upper existence endpoint is attained and
that
\[
\beta_0^*<b_{\rm sol}<\beta_{\rm N}^*,\qquad
b\ge\beta_{\rm N}^*\ \Longrightarrow\ \text{no nonzero weak solution}.
\]
Thus, in addition to the alternative in \cite{Han}, we obtain information on the number of solutions, their
energies and the upper endpoint of existence.
\end{enumerate}
\end{remark}

Table~\ref{tab:results} summarizes the results. Except in the nonexistence cases, the numbers of solutions
are lower bounds. The indicated ranges may overlap and need not cover all $b>0$.

\makeatletter\setlength{\@fptop}{0pt}\makeatother
\begin{table}[!htbp]
\centering
\caption{Parameter ranges, solutions and energy levels.}\label{tab:results}
\small
\setlength{\tabcolsep}{4pt}
\renewcommand{\arraystretch}{1.12}
\begin{tabular}{@{}p{0.285\linewidth}p{0.365\linewidth}p{0.31\linewidth}@{}}
\hline
\textbf{Parameter range} & \textbf{Number and type of solutions} & \textbf{Energy levels}\\[4pt]
\hline
$b=0$ & At least one positive ground state at the mountain pass level. & $J_0(v_0)=c_0$\newline $0<c_0<S^2/4$\\[7pt]
$0<b<b_0$ & At least one positive mountain pass solution $v_b$. & $J_b(v_b)=c_b>0$\\[7pt]
$\kap-\delta<b<\kap$ & At least two positive solutions: $u_b$, a local minimizer; $v_b$, a mountain pass solution.\textsuperscript{a} & $J_b(u_b)<0<J_b(v_b)$\newline $\inf_HJ_b=-\infty$\\[7pt]
$\kap\le b<\bz^*$ & At least two positive solutions: $u_b$, a global minimizer; $v_b$, a mountain pass solution.\textsuperscript{a} & $J_b(u_b)<0<J_b(v_b)$\\[7pt]
$b=\bz^*$ & At least two positive solutions: $u_b$, a global minimizer; $v_b$, a mountain pass solution.\textsuperscript{a} & $J_b(u_b)=0<J_b(v_b)$\\[7pt]
$\bz^*<b<\bz^*+\varepsilon$ & At least two positive solutions: $u_b$, a local minimizer; $v_b$, a mountain pass solution.\textsuperscript{a} & $0<J_b(u_b)<J_b(v_b)$\\[7pt]
$b=b_{\rm sol}$ & At least one nonzero solution; its variational type is not specified.\textsuperscript{a,c} & $J_{b_{\rm sol}}(u)>0$\\[7pt]
$b\ge\bn^*$ & No nonzero solution. & Only $u=0$, with\newline $J_b(0)=0$\\[7pt]
$\bn^*-\eta<b<\infty$ & No nonzero solution.\textsuperscript{b} & Only $u=0$, with\newline $J_b(0)=0$\\[7pt]
\hline
\end{tabular}
\par\smallskip
\begin{minipage}{\linewidth}
\footnotesize
\noindent\textsuperscript{a} Assumption \eqref{eq:H} is required. The constants $\delta$ and $\varepsilon$ are given by Theorem~\ref{thm:two}.\par\smallskip
\noindent\textsuperscript{b} This row requires $\bn^*>\kap$; $\eta>0$ is given by Theorem~\ref{thm:nonexist}.\par\smallskip
\noindent\textsuperscript{c} The endpoint $b_{\rm sol}$ is defined in Corollary~\ref{cor:actual}. Its energy is positive
by \eqref{eq:nonnegative}, since $b_{\rm sol}>\bz^*$ and, for $u\ne0$,\par\smallskip
\[
J_{b_{\rm sol}}(u)\ge\frac{b_{\rm sol}-\bz^*}{4}\mathcal A(u)^2>0.
\]
\end{minipage}
\end{table}

For the mountain pass solutions obtained for small $b>0$, we recall from Theorem~\ref{thm:limit} that, as
$b\to0^+$,
\[
\operatorname{dist}_H(v_b,\mathcal G_*)\to0,\qquad c_b=c_0+\frac b4a_*^2+o(b).
\]

The rest of the paper is organized as follows.
In Section~\ref{sec:compact} we establish the compactness results needed below. In Section~\ref{sec:fibers}
we study the two extremal parameters and verify \eqref{eq:H} for domains containing a sufficiently large
ball. Section~\ref{sec:two} is devoted to the proofs of Theorems~\ref{thm:two}, \ref{thm:smallb} and
\ref{thm:limit}. Finally, in Section~\ref{sec:nonexist} we prove Theorem~\ref{thm:nonexist} and show that
the upper existence endpoint is attained under \eqref{eq:H}.
\clearpage

\section{Variational setting and compactness}\label{sec:compact}

Unless otherwise specified, all integrals are taken over $\Om$. We use the notation in \eqref{eq:ABCD} and
write $\norm{u}=\norm{\nabla u}_2$ for the norm of $H=H_0^1(\Om)$. The letter $C$ denotes a positive
constant which may vary from line to line. Its dependence on the parameters will be indicated whenever
necessary.

\begin{lemma}\label{lem:log}
The functional $J_b$ belongs to $C^1(H,\R)$, and
\begin{equation}\label{eq:derivative}
\ip{J_b'(u)}{v}=(1+b{\mathcal{A}}(u))\int\nabla u\cdot\nabla v
-\int(u\ln|u|+u^3)v.
\end{equation}
If $u_n\rightharpoonup u$ in $H$, then ${\mathcal{B}}(u_n)\to {\mathcal{B}}(u)$, ${\mathcal{C}}(u_n)\to {\mathcal{C}}(u)$ and $u_n\ln|u_n|\to u\ln|u|$ in $H^{-1}(\Om)$.
\end{lemma}
\begin{proof}
For every sufficiently small $\epsilon>0$,
\[
|s^2\ln|s||\le C_\epsilon(|s|^{2-\epsilon}+|s|^{2+\epsilon}),
\qquad
|s\ln|s||\le C_\epsilon(|s|^{1-\epsilon}+|s|^{1+\epsilon}).
\]
Choose $\epsilon,\delta>0$ so that
\[
(2+\epsilon)(1+\delta)<4,
\qquad \frac43(1+\epsilon)(1+\delta)<4.
\]
Let $u_n\rightharpoonup u$ in $H$. By the compact Sobolev embedding theorem,
\[
u_n\to u\quad\text{in }L^r(\Om)\ (1\le r<4),
\qquad u_n\to u\quad\text{in measure}.
\]
In view of the above growth estimates, we have
\[
\sup_n\left(\norm{u_n^2\ln|u_n|}_{1+\delta}
+\norm{u_n\ln|u_n|}_{\frac43(1+\delta)}\right)<\infty.
\]
By Vitali's theorem,
\[
\begin{aligned}
{\mathcal{B}}(u_n)&\to{\mathcal{B}}(u),&
\norm{u_n^2\ln|u_n|-u^2\ln|u|}_1&\to0,\\
\norm{u_n\ln|u_n|-u\ln|u|}_{4/3}&\to0,&
\norm{u_n\ln|u_n|-u\ln|u|}_{H^{-1}}&\to0.
\end{aligned}
\]
In particular, $\mathcal C(u_n)\to\mathcal C(u)$. The same estimates ensure the continuity of the
derivative. More precisely,
\[
\ip{{\mathcal{C}}'(u)}v=\int(2u\ln|u|+u)v,
\qquad J_b\in C^1(H,\R).
\]
Differentiating \eqref{eq:energy}, we obtain \eqref{eq:derivative}. The proof is complete.
\end{proof}

\begin{lemma}\label{lem:endpoint}
There is a constant $K_\Om>0$ such that, for every $u\in H$,
\begin{equation}\label{eq:endpointcoercive}
J_\kap(u)\ge\frac12{\mathcal{A}}(u)+\frac18Q(u)-K_\Om {\mathcal{A}}(u)^{4/5},
\qquad Q(u)=\kap {\mathcal{A}}(u)^2-{\mathcal{D}}(u)\ge0.
\end{equation}
In particular, $J_\kap$ is coercive. 
%This conclusion does not require \eqref{eq:H}.
\end{lemma}

\begin{proof}
By the Sobolev inequality with a remainder term due to Br\'ezis and Lieb \cite[(1.4)--(1.5)]{BLrem}, in
dimension four we have
\begin{equation}\label{eq:sobolevremainder}
{\mathcal{A}}(u)-S {\mathcal{D}}(u)^{1/2}\ge c_\Om\norm{u}_{4/3}^2
\end{equation}
for some $c_\Om>0$. The constant $S$ in \eqref{eq:sobolev} coincides with the sharp Sobolev constant in
$\R^4$, as is seen by extending functions by zero and testing with truncated Sobolev extremals supported in
$\Om$.
Factoring the difference of squares, we obtain
\begin{equation}\label{eq:Qremainder}
\begin{aligned}
Q(u)&=S^{-2}\bigl({\mathcal{A}}(u)-S {\mathcal{D}}(u)^{1/2}\bigr)
                 \bigl({\mathcal{A}}(u)+S {\mathcal{D}}(u)^{1/2}\bigr)\\
&\ge c\,{\mathcal{A}}(u)\norm{u}_{4/3}^2.
\end{aligned}
\end{equation}
Since $s^2\ln|s|\le C|s|^{5/2}$, we can estimate the logarithmic term by interpolation between $L^{4/3}$ and
$L^4$ and the Sobolev inequality. Indeed,
\begin{equation}\label{eq:endpointlog}
\begin{aligned}
{\mathcal{C}}(u)&\le C\norm{u}_{5/2}^{5/2}
\le C\norm{u}_{4/3}^{3/4}\norm{u}_4^{7/4}\\
&\le C\bigl({\mathcal{A}}(u)\norm{u}_{4/3}^2\bigr)^{3/8}{\mathcal{A}}(u)^{1/2}\\
&\le C Q(u)^{3/8}{\mathcal{A}}(u)^{1/2}
\le \epsilon Q(u)+C_{\epsilon,\Om}{\mathcal{A}}(u)^{4/5},
\end{aligned}
\end{equation}
where in the last step we have used Young's inequality with exponents $8/3$ and $8/5$.
Taking $\epsilon=1/4$ in \eqref{eq:endpointlog}, we obtain
\[
\begin{aligned}
J_\kap(u)&=\frac12{\mathcal{A}}(u)+\frac14Q(u)-\frac12{\mathcal{C}}(u)+\frac14{\mathcal{B}}(u)\\
&\ge\frac12{\mathcal{A}}(u)+\frac18Q(u)-K_\Om{\mathcal{A}}(u)^{4/5}\\
&\ge\frac12\norm{u}^2-K_\Om\norm{u}^{8/5}
\longrightarrow+\infty\qquad(\norm{u}\to\infty).
\end{aligned}
\]
Hence $J_\kap$ is coercive. The proof is complete.
\end{proof}

\begin{lemma}\label{lem:coercive}
Let $b\ge\kap$. Then $J_b$ is coercive and sequentially weakly lower semicontinuous. Moreover,
\begin{equation}\label{eq:energystrong}
u_n\rightharpoonup u\text{ in }H,\quad J_b(u_n)\to J_b(u)
\quad\Longrightarrow\quad u_n\to u\text{ in }H.
\end{equation}
\end{lemma}
\begin{proof}
Fix $q\in(2,4)$. Since $(s^2\ln|s|)^+\le C_q|s|^q$ and ${\mathcal{D}}(u)\le\kap {\mathcal{A}}(u)^2$,
\begin{equation}\label{eq:coercive}
J_b(u)\ge\frac12{\mathcal{A}}(u)+\frac{b-\kap}{4}{\mathcal{A}}(u)^2-C_q{\mathcal{A}}(u)^{q/2}.
\end{equation}
For $b>\kap$, the right-hand side tends to $+\infty$ as $\norm{u}\to\infty$, since $q<4$.
In fact, Lemma~\ref{lem:endpoint} allows us to include $b=\kap$. Indeed,
\[
\inf_{b\ge\kap}J_b(u)=J_\kap(u)
\ge\frac12\norm{u}^2-K_\Om\norm{u}^{8/5}\longrightarrow+\infty.
\]

Let $u_n\rightharpoonup u$, and put $w_n=u_n-u$. Passing to a subsequence if necessary, set
\[
\norm{w_n}^2\to\ell,\qquad \int|w_n|^4\to d,\qquad d\le\kap\ell^2.
\]
By weak convergence in $H$ and the Br\'ezis--Lieb lemma \cite{BL}, we have
\[
\begin{aligned}
{\mathcal{A}}(u_n)&={\mathcal{A}}(u)+\norm{w_n}^2+o(1),\\
{\mathcal{D}}(u_n)&={\mathcal{D}}(u)+\int|w_n|^4+o(1).
\end{aligned}
\]
By Lemma~\ref{lem:log},
\begin{align}\label{eq:split}
\lim_{n\to\infty}(J_b(u_n)-J_b(u))
&=\frac{1+b{\mathcal{A}}(u)}2\ell+\frac b4\ell^2-\frac d4\nonumber\\
&\ge\frac{1+b{\mathcal{A}}(u)}2\ell+\frac{b-\kap}{4}\ell^2.
\end{align}
For $b\ge\kap$, we choose the subsequence along which $J_b(u_n)$ tends to its lower limit and obtain
\[
\liminf_{n\to\infty}J_b(u_n)-J_b(u)\ge\frac12\ell\ge0.
\]
If, in addition, $J_b(u_n)\to J_b(u)$, then for every subsequence along which $\norm{w_n}^2$ converges we
have
\[
0\ge\frac12\ell\ge0
\quad\Longrightarrow\quad \ell=0
\quad\Longrightarrow\quad u_n\to u\text{ in }H.
\]
This proves \eqref{eq:energystrong}. The proof is complete.
\end{proof}

We next prove the Palais--Smale condition for $J_b$ when $b\ge\kap$. We allow the parameter to vary, as will
be needed in Section~\ref{sec:nonexist}.

\begin{lemma}\label{lem:ps}
Let $b_n\to b\ge\kap$. If $\{u_n\}$ is bounded in $H$ and $J_{b_n}'(u_n)\to0$ in $H^{-1}(\Om)$,
then $\{u_n\}$ has a strongly convergent subsequence. In particular, $J_b$ satisfies the
Palais--Smale condition at every finite level whenever $b\ge\kap$.
\end{lemma}

\begin{proof}
Passing to a subsequence, we may assume that $u_n\rightharpoonup u$ in $H$. We use $w_n$, $\ell$ and $d$ as
in the preceding proof. Testing $J_{b_n}'(u_n)$ with $w_n$ and passing to the limit as in
\cite[(3.10)--(3.11)]{Han}, with $b_n\to b$, we obtain
\begin{equation}\label{eq:defect}
\big(1+b({\mathcal{A}}(u)+\ell)\big)\ell=d.
\end{equation}
%Indeed, Lemma~\ref{lem:log} gives
%\[
%\int u_n\ln|u_n|w_n
%=\ip{u_n\ln|u_n|-u\ln|u|}{w_n}+\ip{u\ln|u|}{w_n}=o(1).
%\]
%Expanding the cubic term, we have
%\[
%\int u_n^3w_n-\int|w_n|^4
%=\int u^3w_n+3\int u^2w_n^2+3\int uw_n^3=o(1).
%\]
%Here $\int u^3w_n\to0$ by weak $L^4$ convergence. For $j=2,3$, approximation of $u$ in $L^4$
%by bounded functions gives
%\[
%\begin{aligned}
%\int |u|^{4-j}|w_n|^j
%&\le M^{4-j}\norm{w_n}_j^j
%+\left(\int_{\{|u|>M\}}|u|^4\right)^{(4-j)/4}\norm{w_n}_4^j,\\
%\limsup_{n\to\infty}\int |u|^{4-j}|w_n|^j
%&\le C\left(\int_{\{|u|>M\}}|u|^4\right)^{(4-j)/4}
%\longrightarrow0\quad(M\to\infty).
%\end{aligned}
%\]
%Thus testing with $w_n$ yields \eqref{eq:defect}.
Since $d\le\kap\ell^2$, \eqref{eq:defect} implies
\[
\ell\big(1+b{\mathcal{A}}(u)+(b-\kap)\ell\big)\le0.
\]
Since $b\ge\kap$,
\[
0\ge\ell\bigl(1+b{\mathcal{A}}(u)+(b-\kap)\ell\bigr)\ge\ell\ge0,
\qquad \norm{u_n-u}^2\to\ell=0.
\]
For fixed $b\ge\kap$, it follows from Lemma~\ref{lem:coercive} that
\[
J_b(u_n)\to c\in\R
\quad\Longrightarrow\quad\sup_n\norm{u_n}<\infty.
\]
The preceding argument therefore applies to every Palais--Smale sequence at a finite level.
\end{proof}

The preceding results hold also for $b=\kap$. For $0<b<\kap$, Proposition~\ref{prop:below} shows which
properties fail on $H$. In Lemma~\ref{lem:ball} we shall recover the compactness needed for the proof of
Theorem~\ref{thm:two} by restricting the sequences to a ball.

\begin{lemma}\label{lem:small}
There are $\rho,\alpha,r_*>0$, depending only on $\Om$, such that for every $b>0$,
\[
J_b(u)>0\quad(0<\norm{u}\le\rho),\qquad
J_b(u)\ge\alpha\quad(\norm{u}=\rho).
\]
Every nonzero weak solution of problem \eqref{eq:problem} satisfies $\norm{u}\ge r_*$.
If the parameter is restricted to a compact subset of $(\kap,\infty)$, all weak solutions
are uniformly bounded in $H$.
\end{lemma}

\begin{proof}
For $q\in(2,4)$, we have
\begin{equation}\label{eq:barrier}
J_b(u)\ge\frac12\norm{u}^2-\frac\kap4\norm{u}^4-C_q\norm{u}^q,
\end{equation}
where $C_q$ is independent of $b$. Choose $\rho>0$ so small that
\[
\frac\kap4\rho^2+C_q\rho^{q-2}\le\frac14,
\qquad \alpha=\frac14\rho^2.
\]
Then
\[
J_b(u)\ge\frac14\norm{u}^2>0\quad(0<\norm{u}\le\rho),
\qquad \inf_{\norm{u}=\rho}J_b(u)\ge\alpha.
\]

Taking $u$ as a test function in \eqref{eq:problem}, we find that every nonzero weak solution satisfies
\begin{equation}\label{eq:nehari}
{\mathcal{A}}+b{\mathcal{A}}^2={\mathcal{C}}+{\mathcal{D}}.
\end{equation}
Consequently,
\[
1\le\kap{\mathcal{A}}+C_q{\mathcal{A}}^{(q-2)/2},
\qquad {\mathcal{A}}=\norm{u}^2>0.
\]
Choose $r_*>0$ with $\kap r_*^2+C_qr_*^{q-2}<1$. It follows that $\norm{u}\ge r_*$.

If $b\ge b_1>\kap$, then
\[
{\mathcal{A}}+(b_1-\kap){\mathcal{A}}^2\le C_q{\mathcal{A}}^{q/2}
\quad\Longrightarrow\quad
{\mathcal{A}}^{(4-q)/2}\le\frac{C_q}{b_1-\kap}.
\]
The uniform upper bound follows since $q<4$. The proof is complete.
\end{proof}

\begin{proposition}\label{prop:below}
For every $0<b<\kap$, $J_b$ is unbounded from below and is not weakly lower semicontinuous
on $H$. It also has a noncompact Palais--Smale sequence at the level
\begin{equation}\label{eq:bubblelevel}
c_b^{\mathrm{bub}}=\frac{S^2}{4(1-bS^2)}.
\end{equation}
\end{proposition}

\begin{proof}
Since $b<\kap=\sup_{u\ne0}{\mathcal{D}}(u)/{\mathcal{A}}(u)^2$, one can choose $u$ with ${\mathcal{D}}(u)>b{\mathcal{A}}(u)^2$. Then
\[
\frac{J_b(tu)}{t^4}
=\frac{b{\mathcal{A}}(u)^2-{\mathcal{D}}(u)}4
+O\!\left(\frac{1+\ln t}{t^2}\right)
\longrightarrow\frac{b{\mathcal{A}}(u)^2-{\mathcal{D}}(u)}4<0.
\]
Thus $J_b(tu)\to-\infty$ as $t\to\infty$.

To prove the other two assertions, we use truncated Sobolev extremals. Fix $x_0\in\Om$ and a smooth cutoff
function $\chi$ supported in $\Om$ with $\chi=1$ near $x_0$. In dimension four we take the Sobolev extremals
\cite{Talenti} of the form
\[
U_\epsilon(x)=\frac{2\sqrt2\,\epsilon}{\epsilon^2+|x-x_0|^2}.
\]
Put $v_\epsilon=\chi U_\epsilon$. A direct calculation shows that
\begin{equation}\label{eq:bubblefacts}
{\mathcal{A}}(v_\epsilon)\to S^2,\quad {\mathcal{D}}(v_\epsilon)\to S^2,
\quad v_\epsilon\rightharpoonup0,\quad
-\Delta v_\epsilon-v_\epsilon^3\to0\text{ in }H^{-1}.
\end{equation}
The cutoff error has the explicit form
\[
-\Delta v_\epsilon-v_\epsilon^3
=(\chi-\chi^3)U_\epsilon^3
-2\nabla\chi\cdot\nabla U_\epsilon-U_\epsilon\Delta\chi.
\]
On the support of these cutoff terms,
\[
|U_\epsilon|+|\nabla U_\epsilon|=O(\epsilon),
\qquad
\norm{-\Delta v_\epsilon-v_\epsilon^3}_{H^{-1}}
\le C(\epsilon+\epsilon^3)\to0.
\]
In the remaining integrals we make the change of variables $x-x_0=\epsilon y$. Moreover, by
Lemma~\ref{lem:log},
\[
{\mathcal{B}}(v_\epsilon),\ {\mathcal{C}}(v_\epsilon)\to0,
\qquad v_\epsilon\ln|v_\epsilon|\to0\text{ in }H^{-1}.
\]

Set $t_b=(1-bS^2)^{-1/2}$, so that $1+bt_b^2S^2=t_b^2$. By \eqref{eq:bubblefacts}, the derivative converges
in $H^{-1}$ and the energy converges in $\R$. More precisely,
\[
\begin{aligned}
J_b'(t_bv_\epsilon)
&=t_b^3(-\Delta v_\epsilon-v_\epsilon^3)
+bt_b^3\bigl({\mathcal{A}}(v_\epsilon)-S^2\bigr)(-\Delta v_\epsilon)\\
&\quad-t_bv_\epsilon\ln|t_bv_\epsilon|\longrightarrow0,\\
J_b(t_bv_\epsilon)
&\longrightarrow\frac{t_b^2S^2}{2}
-\frac{t_b^4S^2(1-bS^2)}4
=\frac{S^2}{4(1-bS^2)}=c_b^{\mathrm{bub}}.
\end{aligned}
\]
Moreover,
\[
t_bv_\epsilon\rightharpoonup0,
\qquad \norm{t_bv_\epsilon}^2\longrightarrow t_b^2S^2>0,
\]
so this sequence has no strongly convergent subsequence. Finally, for a sufficiently
large but fixed $t$,
\[
\lim_{\epsilon\to0}J_b(tv_\epsilon)
=\frac{t^2S^2}{2}-\frac{t^4S^2(1-bS^2)}4<0=J_b(0),
\]
which disproves weak lower semicontinuity. The proof is complete.
\end{proof}

The sequence constructed above shows that compactness fails at the level in \eqref{eq:bubblelevel}. Whether
this level is a compactness threshold for sequences with nonzero weak limits is a separate question.

\section{Fibering maps and extremal parameters}\label{sec:fibers}

We now derive the expressions for $\bz(u)$ and $\bn(u)$ in \eqref{eq:betas} from the nonlinear
Rayleigh quotients and explain their roles in the study of $J_b(tu)$.

For $u\ne0$, abbreviate ${\mathcal{A}}={\mathcal{A}}(u)$, ${\mathcal{B}}={\mathcal{B}}(u)$, ${\mathcal{C}}={\mathcal{C}}(u)$ and ${\mathcal{D}}={\mathcal{D}}(u)$. Define
\begin{equation}\label{eq:rayleigh}
R(u)=\frac{{\mathcal{C}}+{\mathcal{D}}-{\mathcal{A}}}{{\mathcal{A}}^2},\qquad
R_0(u)=\frac{2{\mathcal{C}}+{\mathcal{D}}-{\mathcal{B}}-2{\mathcal{A}}}{{\mathcal{A}}^2}.
\end{equation}
Then
\[
\ip{J_b'(u)}u={\mathcal{A}}^2(b-R(u)),\qquad
J_b(u)=\frac{{\mathcal{A}}^2}{4}(b-R_0(u)).
\]
Along the ray $tu$,
\begin{align}
J_b(tu)&=\frac{t^2{\mathcal{A}}}{2}+\frac{t^4}{4}(b{\mathcal{A}}^2-{\mathcal{D}})
-\frac{t^2{\mathcal{C}}}{2}-\frac{t^2{\mathcal{B}}}{2}\ln t+\frac{t^2{\mathcal{B}}}{4},\label{eq:fiberenergy}\\
\frac1t\frac{d}{dt}J_b(tu)&={\mathcal{A}}-{\mathcal{C}}-{\mathcal{B}}\ln t+(b{\mathcal{A}}^2-{\mathcal{D}})t^2.\label{eq:fiberder}
\end{align}

\begin{lemma}\label{lem:fiber}
For every $u\ne0$,
\[
\max_{t>0}R_0(tu)=\bz(u),\qquad
\max_{t>0}R(tu)=\bn(u),
\]
where $\bz$ and $\bn$ are defined in \eqref{eq:betas}. The maximizing values of $t$ are
\begin{equation}\label{eq:tmax}
t_0(u)=\exp\left(1+\frac{{\mathcal{A}}-{\mathcal{C}}}{{\mathcal{B}}}\right),\qquad
t_{\mathrm N}(u)=\exp\left(\frac12+\frac{{\mathcal{A}}-{\mathcal{C}}}{{\mathcal{B}}}\right),
\end{equation}
respectively. Both $\bz$ and $\bn$ are unchanged when $u$ is replaced by $su$ with $s>0$.
\end{lemma}
\begin{proof}
We have
\[
R(tu)=\frac {\mathcal{D}}{{\mathcal{A}}^2}+\frac{{\mathcal{C}}-{\mathcal{A}}+{\mathcal{B}}\ln t}{{\mathcal{A}}^2t^2},\qquad
R_0(tu)=\frac {\mathcal{D}}{{\mathcal{A}}^2}+\frac{2{\mathcal{C}}-{\mathcal{B}}-2{\mathcal{A}}+2{\mathcal{B}}\ln t}{{\mathcal{A}}^2t^2}.
\]
Differentiating with respect to $t$, we obtain
\[
\begin{aligned}
\frac{d}{dt}R(tu)
&=\frac{{\mathcal{B}}-2({\mathcal{C}}-{\mathcal{A}}+{\mathcal{B}}\ln t)}{{\mathcal{A}}^2t^3},\\
\frac{d}{dt}R_0(tu)
&=\frac{4({\mathcal{A}}+{\mathcal{B}}-{\mathcal{C}}-{\mathcal{B}}\ln t)}{{\mathcal{A}}^2t^3}.
\end{aligned}
\]
The numerators are strictly decreasing and vanish at $t_{\mathrm N}(u)$ and $t_0(u)$, respectively. Hence
\[
\begin{aligned}
R(t_{\mathrm N}u)&=\frac{{\mathcal{D}}}{{\mathcal{A}}^2}
+\frac{{\mathcal{B}}}{2{\mathcal{A}}^2}\exp\!\left(\frac{2({\mathcal{C}}-{\mathcal{A}})}{{\mathcal{B}}}-1\right)=\bn(u),\\
R_0(t_0u)&=\frac{{\mathcal{D}}}{{\mathcal{A}}^2}
+\frac{{\mathcal{B}}}{{\mathcal{A}}^2}\exp\!\left(\frac{2({\mathcal{C}}-{\mathcal{A}})}{{\mathcal{B}}}-2\right)=\bz(u).
\end{aligned}
\]
For $s>0$, setting $\tau=ts$, we have
\[
\bn(su)=\max_{t>0}R(tsu)=\max_{\tau>0}R(\tau u)=\bn(u),
\qquad \bz(su)=\bz(u).
\]
\end{proof}

We next show how $\bn(u)$ determines the number of critical points of $t\mapsto J_b(tu)$ and how $\bz(u)$
determines the sign of the energy at a local minimum of this map, if it exists.

Fix $u\ne0$, and put
\[
K=K_b(u)=b\mathcal A^2-\mathcal D,\qquad
g_b(t)=\mathcal A-\mathcal C-\mathcal B\ln t+Kt^2.
\]
By \eqref{eq:fiberder},
\[
\frac{d}{dt}J_b(tu)=t g_b(t),\qquad
g_b'(t)=-\frac{\mathcal B}{t}+2Kt.
\]
If $K\le0$, then
\[
g_b'(t)<0,\qquad
\lim_{t\downarrow0}g_b(t)=+\infty,\qquad
\lim_{t\to\infty}g_b(t)=-\infty.
\]
Thus $g_b$ has a unique zero $t_b$, and
\[
\max_{t>0}J_b(tu)=J_b(t_bu),\qquad
\lim_{t\to\infty}J_b(tu)=-\infty.
\]
If $K>0$, then $\tau=(\mathcal B/(2K))^{1/2}$ is the only critical point of $g_b$ on $(0,\infty)$. We have
\[
\begin{aligned}
&g_b'(t)<0\quad(0<t<\tau),\qquad
g_b'(t)>0\quad(t>\tau),\\
&\min_{t>0}g_b(t)=g_b(\tau)
=\mathcal A-\mathcal C+\frac{\mathcal B}{2}
-\frac{\mathcal B}{2}\ln\frac{\mathcal B}{2K}.
\end{aligned}
\]
Recalling the definition of $\bn(u)$, we see that
\[
\begin{aligned}
g_b(\tau)<0&\ \Longleftrightarrow\ b<\bn(u),\\
g_b(\tau)=0&\ \Longleftrightarrow\ b=\bn(u),\\
g_b(\tau)>0&\ \Longleftrightarrow\ b>\bn(u).
\end{aligned}
\]
Since $g_b(t)\to+\infty$ as $t\to0^+$ and as $t\to\infty$, the map $t\mapsto J_b(tu)$ has two critical
points, one degenerate critical point or no critical point, respectively. In the first case, denote the
zeros of $g_b$ by $t_1$ and $t_2$, where $t_1<\tau<t_2$. At these points,
\[
\left.\frac{d^2}{dt^2}J_b(tu)\right|_{t=t_i}
=2Kt_i^2-\mathcal B\quad(i=1,2),
\]
so $t_1$ is a strict local maximum and $t_2$ is a strict local minimum. To determine the energy at $t_2$, put
\[
K_0=\mathcal B\exp\left(\frac{2(\mathcal C-\mathcal A)}{\mathcal B}-2\right),
\qquad r=\sqrt{\frac{\mathcal B}{K}}>\tau.
\]
Using $g_b(t_2)=0$ and \eqref{eq:betas}, we obtain
\[
\begin{aligned}
&J_b(t_2u)=\frac{t_2^2}{4}(\mathcal B-Kt_2^2),\\
&g_b(r)=\frac{\mathcal B}{2}\ln\frac{K}{K_0},\qquad
K-K_0=\mathcal A^2(b-\bz(u)).
\end{aligned}
\]
Since $g_b$ is strictly increasing on $(\tau,\infty)$,
\[
\operatorname{sgn}J_b(t_2u)=\operatorname{sgn}(r-t_2)
=\operatorname{sgn}g_b(r)=\operatorname{sgn}(b-\bz(u)).
\]
Finally, for $b>\kap$,
\[
K_b(u)=b\mathcal A^2-\mathcal D
\ge(b-\kap)\mathcal A^2>0\qquad(u\ne0).
\]

\begin{proposition}\label{prop:thresholds}
The parameters in \eqref{eq:extrema} satisfy
\begin{equation}\label{eq:bounds}
\kap\le\bz^*\le(1+e^{-2})\kap,
\qquad
\kap\le\bn^*\le\left(1+\frac1{2e}\right)\kap.
\end{equation}
Moreover,
\begin{align}
b<\bz^*&\quad\Longleftrightarrow\quad \text{there exists }u\in H\text{ with }J_b(u)<0,\label{eq:negative}\\
b\ge\bz^*&\quad\Longleftrightarrow\quad J_b(u)\ge0\text{ for all }u\in H.\label{eq:nonnegative}
\end{align}
For every $0<b<\bn^*$, the Nehari set is nonempty, and it is empty for $b>\bn^*$.
\end{proposition}

\begin{proof}
Applying Jensen's inequality with respect to the probability measure ${\rm d}\mu=u^2{\rm d}x/{\mathcal{B}}$,
we obtain
\[
\frac {\mathcal{C}}{\mathcal{B}}=\frac12\int\ln(u^2){\rm d}\mu\le\frac12\ln\frac {\mathcal{D}}{\mathcal{B}}.
\]
Set $q(u)={\mathcal{D}}/{\mathcal{A}}^2$ and $h(u)={\mathcal{B}}{\mathcal{A}}^{-2}\exp(2({\mathcal{C}}-{\mathcal{A}})/{\mathcal{B}})$.
It follows that
\begin{equation}\label{eq:hbound}
0<h(u)\le q(u)e^{-2{\mathcal{A}}/{\mathcal{B}}}\le q(u)\le\kap.
\end{equation}
By \eqref{eq:betas} and \eqref{eq:hbound},
\[
\begin{aligned}
q(u)<\bz(u)&=q(u)+e^{-2}h(u)\le(1+e^{-2})\kap,\\
q(u)<\bn(u)&=q(u)+\frac1{2e}h(u)\le\left(1+\frac1{2e}\right)\kap.
\end{aligned}
\]
Taking suprema and using $\sup_{u\ne0}q(u)=\kap$ proves \eqref{eq:bounds}.
By Lemma~\ref{lem:fiber},
\begin{equation}\label{eq:suprayleigh}
\bz^*=\sup_{u\ne0}R_0(u),\qquad \bn^*=\sup_{u\ne0}R(u).
\end{equation}
Consequently,
\[
\begin{aligned}
b<\bz^*
&\ \Longleftrightarrow\ \exists u\ne0:\ R_0(u)>b
\ \Longleftrightarrow\ \exists u\ne0:\ J_b(u)<0,\\
b\ge\bz^*
&\ \Longleftrightarrow\ \forall u\ne0:\ R_0(u)\le b
\ \Longleftrightarrow\ J_b\ge0\text{ on }H.
\end{aligned}
\]
If $0<b<\bn^*$, choose $u\ne0$ with $\bn(u)>b$. Then
\[
\lim_{t\downarrow0}R(tu)=-\infty<b<R(t_{\mathrm N}(u)u),
\]
and by continuity there exists $t\in(0,t_{\mathrm N}(u))$ such that
\[
R(tu)=b,\qquad \ip{J_b'(tu)}{tu}=0.
\]
If $b>\bn^*$, then $R(u)\le\bn^*<b$ for every $u\ne0$, and the Nehari set is empty.
\end{proof}

Let $\lambda_1$ be the first Dirichlet eigenvalue of $-\Delta$. Then \eqref{eq:hbound}
improves the upper bounds in \eqref{eq:bounds} to $\kap(1+e^{-2-2\lambda_1})$ and
$\kap(1+e^{-1-2\lambda_1}/2)$, respectively. The pointwise relation between the thresholds is
\begin{equation}\label{eq:shiftedratio}
\bn(u)-q(u)=\frac e2\big(\bz(u)-q(u)\big).
\end{equation}
Since $q(u)$ depends on $u$, this relation does not imply that $\bn^*$ is a fixed multiple of $\bz^*$.

\begin{proposition}\label{prop:attainment}
Assume \eqref{eq:H}. Then $\bz^*$ is attained, $\bz^*<\bn^*$, and $J_{\bz^*}$ has a nonzero
nonnegative global minimizer with zero energy.
\end{proposition}

\begin{proof}
For $\kap\le b<\bz^*$, put $m_b=\inf_HJ_b<0$ and choose a minimizing sequence $\{w_n\}$.
By coercivity and weak lower semicontinuity, we have, up to a subsequence,
\[
w_n\rightharpoonup w\text{ in }H,\qquad
m_b\le J_b(w)\le\liminf_nJ_b(w_n)=m_b<0.
\]
By the chain rule for Sobolev functions,
\[
\begin{aligned}
|w|&\in H,& \mathcal A(|w|)&=\mathcal A(w),\\
\mathcal B(|w|)&=\mathcal B(w),&
\mathcal C(|w|)&=\mathcal C(w),&
\mathcal D(|w|)&=\mathcal D(w).
\end{aligned}
\]
Thus $u_b=|w|$ is a nonnegative global minimizer, with
\[
J_b(u_b)=m_b<0=J_b(0),\qquad u_b\ne0,\qquad J_b'(u_b)=0.
\]

Take $b_n\uparrow\bz^*$ with $b_n>\kap$ and put $u_n=u_{b_n}$. Since $J_{b_n}(u_n)<0$ and $b_n\ge b_1>\kap$,
it follows from \eqref{eq:coercive} that $\{u_n\}$ is bounded in $H$. Moreover,
\[
0\le J_{\bz^*}(u_n)
=J_{b_n}(u_n)+\frac{\bz^*-b_n}{4}{\mathcal{A}}(u_n)^2
\le\frac{\bz^*-b_n}{4}{\mathcal{A}}(u_n)^2\to0.
\]
Along a subsequence, $u_n\rightharpoonup u_0$, and
\[
0\le J_{\bz^*}(u_0)\le\liminf_n J_{\bz^*}(u_n)=0.
\]
By \eqref{eq:energystrong} and Lemma~\ref{lem:small},
\[
u_n\to u_0\text{ in }H,\qquad
\norm{u_0}=\lim_n\norm{u_n}\ge r_*>0,\qquad u_0\ge0.
\]
Since $u_0\ne0$ and $J_{\bz^*}(u_0)=0$, we have
\[
0=J_{\bz^*}(u_0)=\frac{\mathcal A(u_0)^2}{4}\bigl(\bz^*-R_0(u_0)\bigr),
\]
which implies that $R_0(u_0)=\bz^*$. It then follows from Lemma~\ref{lem:fiber} and \eqref{eq:extrema} that
\[
\bz^*=R_0(u_0)\le\max_{t>0}R_0(tu_0)=\bz(u_0)\le\bz^*.
\]
Hence $\bz(u_0)=\bz^*$, and the supremum is attained at $u_0$.
Finally, it follows from \eqref{eq:shiftedratio} that
\[
\bn^*\ge\bn(u_0)
=\bz^*+\left(\frac e2-1\right)\bigl(\bz^*-q(u_0)\bigr)>\bz^*,
\]
since $q(u_0)\le\kap<\bz^*$. The proof is complete.
\end{proof}

%\subsection{A sufficient condition for the multiplicity hypothesis}\label{sec:domains}

We conclude this section by verifying \eqref{eq:H} for domains containing a sufficiently large ball.

%Amplitude invariance of $\bz$ separates the two scalings.

\begin{proposition}\label{prop:large}
There exists $R_0>0$ such that every bounded smooth domain in $\R^4$ containing a ball of radius $R_0$ satisfies \eqref{eq:H}. Consequently, every sufficiently large dilation of a fixed bounded smooth domain satisfies \eqref{eq:H}.
\end{proposition}
\begin{proof}
The constant $S$ in \eqref{eq:sobolev} is the same for all bounded domains, as observed in the proof of
Lemma~\ref{lem:endpoint}. We first construct a test function on the unit ball and then dilate it.

Choose a radial cutoff $\chi\in C_c^\infty(B_1)$, with $0\le\chi\le1$ and $\chi=1$ on $B_{1/2}$. Set
\[
w_\epsilon(x)=\chi(x)\frac{2\sqrt2\,\epsilon}{\epsilon^2+|x|^2},
\qquad L_\epsilon=\ln(1/\epsilon).
\]
Integrating in polar coordinates, we obtain, as $\epsilon\downarrow0$,
\begin{align}
{\mathcal{A}}(w_\epsilon)&=S^2+O(\epsilon^2),&
{\mathcal{D}}(w_\epsilon)&=S^2+O(\epsilon^4),\label{eq:largeAD}\\
{\mathcal{B}}(w_\epsilon)&=16\pi^2\epsilon^2L_\epsilon+O(\epsilon^2),&
{\mathcal{C}}(w_\epsilon)&=O(\epsilon^2L_\epsilon).\label{eq:largeBC}
\end{align}
We give the details for the logarithmic integral. Setting $r=\epsilon t$ and $T=(2\epsilon)^{-1}$, we have
\[
\int_{B_{1/2}}w_\epsilon^2\ln w_\epsilon
=16\pi^2\epsilon^2\left[\ln(2\sqrt2/\epsilon)I(T)-K(T)\right],
\]
where
\[
\begin{aligned}
I(T)&=\int_0^T\frac{t^3}{(1+t^2)^2}\,dt
=\ln T-\frac12+O(T^{-2}),\\
K(T)&=\int_0^T\frac{t^3\ln(1+t^2)}{(1+t^2)^2}\,dt
=(\ln T)^2-\frac12+O(T^{-2}\ln T).
\end{aligned}
\]
Since $\ln T=L_\epsilon-\ln2$, the terms of order $L_\epsilon^2$ cancel. More precisely,
\[
\begin{aligned}
\ln(2\sqrt2/\epsilon)I(T)-K(T)
&=(L_\epsilon+\ln(2\sqrt2))
\bigl(L_\epsilon-\ln2-\tfrac12+O(\epsilon^2)\bigr)\\
&\quad-(L_\epsilon-\ln2)^2+\tfrac12+O(\epsilon^2L_\epsilon)
=O(L_\epsilon).
\end{aligned}
\]
On the fixed annulus $B_1\setminus B_{1/2}$, write $w_\epsilon=\epsilon a_\epsilon$, where $a_\epsilon$ is uniformly bounded. With $0^2\ln0=0$,
\[
\begin{aligned}
\left|\int_{B_1\setminus B_{1/2}}w_\epsilon^2\ln w_\epsilon\right|
&\le\epsilon^2L_\epsilon\int_{B_1\setminus B_{1/2}}a_\epsilon^2
+\epsilon^2\int_{B_1\setminus B_{1/2}}|a_\epsilon^2\ln a_\epsilon|\\
&=O(\epsilon^2L_\epsilon).
\end{aligned}
\]
Hence $\mathcal C(w_\epsilon)=O(\epsilon^2L_\epsilon)$. The remaining estimates in
\eqref{eq:largeAD}--\eqref{eq:largeBC} follow by the same change of variables and the estimates on the
annulus.

Write ${\mathcal{A}}_\epsilon={\mathcal{A}}(w_\epsilon)$, and similarly for ${\mathcal{B}}_\epsilon,{\mathcal{C}}_\epsilon,{\mathcal{D}}_\epsilon$. It follows that, for fixed positive constants $c_1,c_2$ and small $\epsilon$,
\[
0\le\kap-\frac{{\mathcal{D}}_\epsilon}{{\mathcal{A}}_\epsilon^2}\le c_1\epsilon^2,
\qquad
\frac{{\mathcal{B}}_\epsilon}{{\mathcal{A}}_\epsilon^2}
\exp\left(\frac{2{\mathcal{C}}_\epsilon}{{\mathcal{B}}_\epsilon}\right)
\ge c_2\epsilon^2L_\epsilon.
\]
The second inequality follows from the boundedness of $\mathcal C_\epsilon/\mathcal B_\epsilon$. We now fix
$\epsilon>0$ so small that
\begin{equation}\label{eq:trialstrict}
\frac{{\mathcal{D}}_\epsilon}{{\mathcal{A}}_\epsilon^2}
+e^{-2}\frac{{\mathcal{B}}_\epsilon}{{\mathcal{A}}_\epsilon^2}
\exp\left(\frac{2{\mathcal{C}}_\epsilon}{{\mathcal{B}}_\epsilon}\right)>\kap.
\end{equation}

For $R>0$, put $w_{\epsilon,R}(x)=w_\epsilon(x/R)$ on $B_R$. The four integrals scale as ${\mathcal{A}}_R=R^2{\mathcal{A}}_\epsilon$, ${\mathcal{B}}_R=R^4{\mathcal{B}}_\epsilon$, ${\mathcal{C}}_R=R^4{\mathcal{C}}_\epsilon$ and ${\mathcal{D}}_R=R^4{\mathcal{D}}_\epsilon$. Therefore
\[
\bz(w_{\epsilon,R})=\frac{{\mathcal{D}}_\epsilon}{{\mathcal{A}}_\epsilon^2}
+e^{-2}\frac{{\mathcal{B}}_\epsilon}{{\mathcal{A}}_\epsilon^2}
\exp\left(\frac{2{\mathcal{C}}_\epsilon}{{\mathcal{B}}_\epsilon}
-\frac{2{\mathcal{A}}_\epsilon}{R^2{\mathcal{B}}_\epsilon}\right).
\]
By \eqref{eq:trialstrict},
\[
\lim_{R\to\infty}\bz(w_{\epsilon,R})
=\frac{{\mathcal{D}}_\epsilon}{{\mathcal{A}}_\epsilon^2}
+e^{-2}\frac{{\mathcal{B}}_\epsilon}{{\mathcal{A}}_\epsilon^2}
\exp\!\left(\frac{2{\mathcal{C}}_\epsilon}{{\mathcal{B}}_\epsilon}\right)>\kap.
\]
Choose $R_0$ such that $\bz(w_{\epsilon,R_0})>\kap$. If $B_{R_0}(x_0)\subset\Om$, we translate the test
function and extend it by zero to obtain
\[
\widetilde w(x)=
\begin{cases}
w_{\epsilon,R_0}(x-x_0),&x\in B_{R_0}(x_0),\\
0,&x\in\Om\setminus B_{R_0}(x_0),
\end{cases}
\qquad
\widetilde w\in H_0^1(\Om),
\]
and
\[
\bz^*\ge\bz(\widetilde w)=\bz(w_{\epsilon,R_0})>\kap.
\]
Finally, for any fixed domain $\Om_0$ and ball $B_r(x_0)\subset\Om_0$,
\[
B_{tr}(tx_0)\subset t\Om_0,\qquad
tr\ge R_0\quad\text{if }t\ge R_0/r.
\]
The first assertion therefore applies to every sufficiently large dilation.
\end{proof}

\section{Positive solutions}\label{sec:two}

We first prove Theorem~\ref{thm:two}. The main difference between the two cases is that for $b\ge\kap$ the
Palais--Smale condition holds at every finite level, whereas for $b<\kap$ close to $\kap$ we shall work in a
fixed ball. We then turn to the case of small $b>0$ and study the behavior of the mountain pass solutions as
$b\to0^+$.

\subsection{Auxiliary estimates}\label{subsec:aux}

To construct positive critical points, put $u^+=\max\{u,0\}$ and $u^-=\max\{-u,0\}$, and define
\begin{equation}\label{eq:positivefunctional}
J_b^+(u)=\frac12\norm{u}^2+\frac b4\norm{u}^4
-\frac14\int(u^+)^4-\frac12\int(u^+)^2\ln u^+
+\frac14\int(u^+)^2.
\end{equation}

We shall use the continuity of the maps $v\mapsto v^+$ and $v\mapsto |v|$ from $H$ into $H$. Let $v_n\to v$
in $H$. Passing to a subsequence, we may assume that $v_n\to v$ almost everywhere in $\Om$. By the chain
rule,
\[
\begin{aligned}
\nabla v_n^+-\nabla v^+
&=\mathbf1_{\{v_n>0\}}(\nabla v_n-\nabla v)
+(\mathbf1_{\{v_n>0\}}-\mathbf1_{\{v>0\}})\nabla v,\\
\norm{\nabla v_n^+-\nabla v^+}_2
&\le\norm{v_n-v}
+\norm{(\mathbf1_{\{v_n>0\}}-\mathbf1_{\{v>0\}})\nabla v}_2\to0.
\end{aligned}
\]
In the last term we have used the fact that $\nabla v=0$ almost everywhere on $\{v=0\}$ and the dominated
convergence theorem. Since the same argument applies to every subsequence and also to $-v_n$, we obtain
\[
v_n^+\to v^+,\qquad v_n^-\to v^-,\qquad
|v_n|=v_n^++v_n^-\to|v|\quad\text{in }H.
\]
In particular, if $\gamma$ is a continuous path in $H$, so are $|\gamma|$ and $\gamma^+$.

\begin{lemma}\label{lem:positive}
For $b\ge\kap$, the functional $J_b^+$ is coercive, weakly lower semicontinuous and satisfies the
Palais--Smale condition. It also satisfies \eqref{eq:energystrong}. For every $b>0$, each critical
point of $J_b^+$ is nonnegative and is a critical point of $J_b$, and every nonzero nonnegative
weak solution of \eqref{eq:problem} is positive in $\Om$.
\end{lemma}

\begin{proof}
We first verify the assertions concerning $J_b^+$ for $b\ge\kap$. If $b>\kap$, we can argue as in
\eqref{eq:coercive}. For $b=\kap$, put
\[
Q_+(u)=\kap {\mathcal{A}}(u)^2-\int(u^+)^4\ge Q(u).
\]
Since the logarithmic integral involving $u^+$ is bounded above by $C\norm{u}_{5/2}^{5/2}$, we deduce as in
\eqref{eq:endpointlog} that
\[
J_\kap^+(u)\ge\frac12{\mathcal{A}}(u)+\frac18Q_+(u)-K_\Om {\mathcal{A}}(u)^{4/5}.
\]
Hence $J_\kap^+$ is coercive.

Let $u_n\rightharpoonup u$ in $H$ and set $w_n=u_n-u$. Applying the generalized Br\'ezis--Lieb lemma
\cite{BL} to $s\mapsto(s^+)^4$, we have
\[
\int(u_n^+)^4=\int(u^+)^4+\int(w_n^+)^4+o(1).
\]
Passing to a subsequence, we may assume that $\ell=\lim\norm{w_n}^2$ and
$d_+=\lim\int(w_n^+)^4\le\kap\ell^2$, where the inequality follows from the Sobolev embedding. By
Lemma~\ref{lem:log},
\[
\begin{aligned}
\lim_n\bigl(J_b^+(u_n)-J_b^+(u)\bigr)
&=\frac{1+b{\mathcal{A}}(u)}2\ell+\frac b4\ell^2-\frac{d_+}4\\
&\ge\frac{1+b{\mathcal{A}}(u)}2\ell+\frac{b-\kap}4\ell^2\ge\frac12\ell.
\end{aligned}
\]
Choosing the subsequence so that the energies tend to their lower limit, we obtain the weak lower
semicontinuity of $J_b^+$. If $J_b^+(u_n)\to J_b^+(u)$, the last inequality forces $\ell=0$. This proves
\eqref{eq:energystrong}.

Now let $\{u_n\}$ be a Palais--Smale sequence for $J_b^+$. By coercivity, $\{u_n\}$ is bounded in $H$.
Taking $u_n^-$ as a test function, we find
\[
-(1+b{\mathcal{A}}(u_n))\norm{u_n^-}^2=o(1).
\]
Thus $u_n^-\to0$ in $H$. In view of the estimates in Lemma~\ref{lem:log},
\[
\begin{aligned}
\norm{J_b'(u_n)-(J_b^+)'(u_n)}_{H^{-1}}
&\le\norm{u_n^-\ln u_n^-+(u_n^-)^3}_{H^{-1}}\longrightarrow0,\\
J_b'(u_n)&\longrightarrow0.
\end{aligned}
\]
We can therefore apply Lemma~\ref{lem:ps} to obtain a strongly convergent subsequence. For any $b>0$, if $u$
is a critical point of $J_b^+$, then
\[
0=\ip{(J_b^+)'(u)}{u^-}
=-(1+b{\mathcal{A}}(u))\norm{u^-}^2
\quad\Longrightarrow\quad u\ge0,\quad J_b'(u)=0.
\]

It remains to prove the positivity of a nontrivial nonnegative weak solution $u$. Put
$a=1+b{\mathcal{A}}(u)$ and write
\[
-\Delta u=V(x)u+g(x),\qquad
V=\frac{u^2+\ln^+u}{a}\in L^2(\Om),\qquad
g=\frac{u\min\{\ln u,0\}}a\in L^\infty(\Om).
\]
By the Br\'ezis--Kato iteration \cite{BK}, we have
\[
u\in L^r(\Om)\qquad(1\le r<\infty).
\]
To see this, we test the equation with truncated powers of $u$ and apply Young's inequality to the bounded
term. In view of
\[
\norm{V\,\mathbf1_{\{|V|>M\}}}_2\longrightarrow0\qquad(M\to\infty)
\]
we can absorb the contribution of the potential on the set where it is large. For $0<\epsilon<1$,
\[
|s\ln s+s^3|\le C_\epsilon(s^{1-\epsilon}+s^{1+\epsilon}+s^3)
\qquad(s\ge0).
\]
Since $\Om$ is bounded, the right-hand side of the equation belongs to $L^r(\Om)$ for every $1<r<\infty$. By
the global estimates for the Dirichlet problem and the Sobolev embedding theorem,
\[
\begin{aligned}
u\ln u+u^3\in L^r(\Om)\quad(1<r<\infty)
&\quad\Longrightarrow\quad u\in W^{2,r}(\Om)\quad(1<r<\infty),\\
W^{2,r}(\Om)\hookrightarrow C^{1,\theta}(\overline\Om)
\quad\left(r>\frac4{1-\theta}\right)
&\quad\Longrightarrow\quad u\in C^{1,\theta}(\overline\Om)\quad(0<\theta<1).
\end{aligned}
\]

We take this continuous representative of $u$. Since its trace vanishes, $u=0$ on $\partial\Om$.
Define a nondecreasing function $g_0$ on $[0,\infty)$ by $g_0(s)=s|\ln s|$ for $0\le s\le e^{-1}$ and $g_0(s)=e^{-1}$ for $s\ge e^{-1}$.
Then $-a\Delta u+g_0(u)\ge0$, and
\[
\int_{0^+}\frac{{\rm d}s}{\sqrt{s g_0(s)}}
=\int_{0^+}\frac{{\rm d}s}{s\sqrt{|\ln s|}}=\infty.
\]
Applying the strong maximum principle of V\'azquez \cite[Theorem~1]{Vazquez} with $\beta=g_0/a$, we conclude
that $u>0$ in $\Om$. The proof is complete.
\end{proof}

The next lemma is motivated by the work of Faraci and Silva \cite[Corollaries 3.1--3.2 and Proposition
3.4]{FS}.

\begin{lemma}\label{lem:K}
Under \eqref{eq:H}, the set
\[
\mathcal K=\{u\in H\setminus\{0\}:J_{\bz^*}^+(u)=0\}
\]
is nonempty and compact in $H$, and its distance from zero is positive. For every sufficiently small $d>0$,
\begin{equation}\label{eq:gap}
\sigma_d:=\inf_{\operatorname{dist}(u,\mathcal K)=d}J_{\bz^*}^+(u)>0.
\end{equation}
\end{lemma}

\begin{proof}
The identity
\begin{equation}\label{eq:truncidentity}
J_b^+(u)=J_b(u^+)+\frac12\norm{u^-}^2
+\frac b4\big(2\norm{u^+}^2\norm{u^-}^2+\norm{u^-}^4\big)
\end{equation}
and \eqref{eq:nonnegative} imply
\[
J_{\bz^*}^+\ge0,\qquad
\mathcal K=\{u\in H\setminus\{0\}:u\ge0,\ J_{\bz^*}(u)=0\}.
\]
By Proposition~\ref{prop:attainment} and Lemma~\ref{lem:small}, we have
\[
\mathcal K\ne\varnothing,\qquad
(J_{\bz^*}^+)'(u)=0\ (u\in\mathcal K),\qquad
\operatorname{dist}(0,\mathcal K)\ge r_*>0.
\]
Let $\{u_n\}\subset\mathcal K$. By coercivity, $\sup_n\norm{u_n}<\infty$. Passing to a subsequence, we have
$u_n\rightharpoonup u$ in $H$ and
\[
0\le J_{\bz^*}^+(u)\le\liminf_nJ_{\bz^*}^+(u_n)=0.
\]
By Lemma~\ref{lem:positive},
\[
u_n\to u\text{ in }H,\qquad \norm{u}\ge r_*,\qquad u\in\mathcal K.
\]
Thus $\mathcal K$ is compact.

Fix $0<d<\frac12\operatorname{dist}(0,\mathcal K)$. If $\sigma_d=0$, choose $u_n$ with
\[
\operatorname{dist}(u_n,\mathcal K)=d,\qquad
J_{\bz^*}^+(u_n)\to0,\qquad
\norm{u_n}\ge\operatorname{dist}(0,\mathcal K)-d>0.
\]
Arguing as above, we find, up to a subsequence,
\[
u_n\to u\text{ in }H,\qquad
J_{\bz^*}^+(u)=0,\qquad
\norm{u}\ge\operatorname{dist}(0,\mathcal K)-d>0.
\]
Hence $u\in\mathcal K$, whereas
\[
\operatorname{dist}(u,\mathcal K)
=\lim_n\operatorname{dist}(u_n,\mathcal K)=d>0,
\]
a contradiction. The proof is complete.
\end{proof}

For $b$ slightly less than $\kap$, we shall need the following compactness result on a ball.

\begin{lemma}\label{lem:ball}
Let $R>0$ and $0<b\le\kap$ satisfy
\begin{equation}\label{eq:ballcondition}
(\kap-b)R^2<1.
\end{equation}
Then both $J_b$ and $J_b^+$ are sequentially weakly lower semicontinuous on the closed ball
\[
\overline B_R=\{u\in H:\norm{u}\le R\}.
\]
If $\{u_n\}\subset\overline B_R$ and either $J_b'(u_n)\to0$ or $(J_b^+)'(u_n)\to0$ in $H^{-1}(\Om)$, then $\{u_n\}$ has a strongly convergent subsequence.
\end{lemma}
\begin{proof}
Let $\{u_n\}\subset\overline B_R$ and $u_n\rightharpoonup u$ in $H$. Choose a subsequence along which
$J_b(u_n)$ tends to its lower limit and $\ell=\lim\norm{u_n-u}^2\le R^2$. By \eqref{eq:split},
\begin{equation}\label{eq:ballsplit}
\begin{aligned}
\liminf_{n\to\infty}\bigl(J_b(u_n)-J_b(u)\bigr)
&\ge\frac{1+b{\mathcal{A}}(u)}2\ell-\frac{\kap-b}{4}\ell^2\\
&\ge\left(\frac12-\frac{(\kap-b)R^2}{4}\right)\ell\ge0.
\end{aligned}
\end{equation}
For $J_b^+$, we again choose a subsequence along which the energies tend to their lower limit. With
$w_n=u_n-u$, we have, as in the proof of Lemma~\ref{lem:positive},
\[
\int(u_n^+)^4=\int(u^+)^4+\int(w_n^+)^4+o(1),\qquad
d_+:=\lim_n\int(w_n^+)^4\le\kap\ell^2.
\]
The lower-order terms converge by Lemma~\ref{lem:log}. Hence
\[
\begin{aligned}
\liminf_n\bigl(J_b^+(u_n)-J_b^+(u)\bigr)
&=\frac{1+b\mathcal A(u)}2\ell+\frac b4\ell^2-\frac{d_+}4\\
&\ge\left(\frac12-\frac{(\kap-b)R^2}{4}\right)\ell\ge0.
\end{aligned}
\]

Suppose next that $J_b'(u_n)\to0$. Since $\{u_n\}$ is bounded, we may repeat the calculation leading to
\eqref{eq:defect} to obtain
\begin{equation}\label{eq:balldefect}
0\ge\ell\bigl(1+b{\mathcal{A}}(u)-(\kap-b)\ell\bigr)
\ge\ell\bigl(1-(\kap-b)R^2\bigr).
\end{equation}
Recalling that $1-(\kap-b)R^2>0$, we deduce from \eqref{eq:balldefect} that
\[
\ell=0,\qquad \norm{u_n-u}\to0.
\]

If $(J_b^+)'(u_n)\to0$, then
\[
\begin{aligned}
o(1)&=\ip{(J_b^+)'(u_n)}{u_n^-}
=-(1+b{\mathcal{A}}(u_n))\norm{u_n^-}^2,\\
\norm{u_n^-}&\to0,\qquad
\norm{J_b'(u_n)-(J_b^+)'(u_n)}_{H^{-1}}\to0.
\end{aligned}
\]
Thus $J_b'(u_n)\to0$, and the preceding argument applies. The proof is complete.
\end{proof}

\subsection{Proof of the multiplicity theorem}\label{subsec:twoproof}

\begin{proof}[Proof of Theorem~\ref{thm:two}]
By Proposition~\ref{prop:attainment}, $\kap<\bz^*<\bn^*$. We distinguish two cases according to the position
of $b$ relative to $\kap$. In each case $c_b$ denotes the mountain pass level of $J_b^+$ for the endpoint
chosen below.

\medskip\noindent\textit{Case 1. $\kap\le b<\bz^*+\varepsilon$.}

For $\kap\le b\le\bz^*$, Proposition~\ref{prop:attainment} and its proof provide a nonnegative global
minimizer $u_b\ne0$ of $J_b$. By Lemma~\ref{lem:positive}, $u_b>0$ in $\Om$. It remains to find a local
minimizer when $b$ is slightly larger than $\bz^*$.

Fix $u_0\in\mathcal K$ and choose $d$ as in Lemma~\ref{lem:K}. Put
\[
\mathcal K_d=\{u\in H:\operatorname{dist}(u,\mathcal K)\le d\}.
\]
We claim that $\mathcal K_d$ is weakly sequentially closed. Indeed, let $\{u_n\}\subset\mathcal K_d$ and
$u_n\rightharpoonup u$ in $H$. Since $\mathcal K$ is compact, we can choose $z_n,z\in\mathcal K$ such that,
up to a subsequence,
\[
\norm{u_n-z_n}=\operatorname{dist}(u_n,\mathcal K)\le d,
\qquad z_n\to z.
\]
Therefore
\[
\operatorname{dist}(u,\mathcal K)\le\norm{u-z}
\le\liminf_n\norm{u_n-z_n}\le d,
\qquad u\in\mathcal K_d.
\]

For $b>\bz^*$,
\[
J_b^+(u_0)=\frac{b-\bz^*}{4}\norm{u_0}^4,
\qquad
J_b^+(u)\ge\sigma_d\quad\text{if }\operatorname{dist}(u,\mathcal K)=d.
\]
The set $\mathcal K_d$ is bounded, since
\[
\norm{u}\le\max_{z\in\mathcal K}\norm{z}+d\qquad(u\in\mathcal K_d).
\]
Thus every minimizing sequence for $J_b^+$ on $\mathcal K_d$ has a subsequence converging weakly to some
$u_b\in\mathcal K_d$. By weak lower semicontinuity, $u_b$ is a minimizer. For
$0<b-\bz^*<4\sigma_d/\norm{u_0}^4$, we have
\[
J_b^+(u_b)=\min_{\mathcal K_d}J_b^+
\le\frac{b-\bz^*}{4}\norm{u_0}^4<\sigma_d,
\qquad \operatorname{dist}(u_b,\mathcal K)<d.
\]
Thus
\[
(J_b^+)'(u_b)=0,\qquad u_b\ne0,
\qquad u_b>0\text{ in }\Om
\]
by Lemma~\ref{lem:positive}. Moreover,
\[
J_b(u_b)=J_{\bz^*}(u_b)+\frac{b-\bz^*}{4}\norm{u_b}^4
\ge\frac{b-\bz^*}{4}\norm{u_b}^4>0.
\]

We have proved that $u_b$ is a local minimizer of $J_b^+$ for $b\in(\bz^*,\bz^*+4\sigma_d/\norm{u_0}^4)$. To
show that $u_b$ also minimizes $J_b$ locally, set $d_b=d-\operatorname{dist}(u_b,\mathcal K)>0$. Since
$u_b^+=u_b$ and $u_b^-=0$, by the continuity of $v\mapsto v^\pm$ we can choose $r>0$ such that
\[
\norm{v-u_b}<r\quad\Longrightarrow\quad
\norm{v^+-u_b}<d_b,\qquad\norm{v^-}<\rho.
\]
The distance inequality
\[
\operatorname{dist}(v^+,\mathcal K)
\le\norm{v^+-u_b}+\operatorname{dist}(u_b,\mathcal K)<d
\]
therefore shows that
\[
\norm{v-u_b}<r\quad\Longrightarrow\quad v^+\in\mathcal K_d,
\quad\norm{v^-}<\rho.
\]
Applying Lemma~\ref{lem:small} to $v^-$ and using the minimality of $u_b$ on $\mathcal K_d$, we obtain
\[
\begin{aligned}
J_b(v)&=J_b(v^+)+J_b(v^-)+\frac b2\norm{v^+}^2\norm{v^-}^2\\
&\ge J_b(v^+)=J_b^+(v^+)\ge J_b^+(u_b)=J_b(u_b).
\end{aligned}
\]

We next construct a second solution with energy greater than $J_b(u_b)$. Since \eqref{eq:barrier} also holds
for $J_b^+$, we can choose $0<\rho<\operatorname{dist}(0,\mathcal K_d)$ and $\alpha>0$, independent of
$b>0$, such that $J_b^+(u)\ge\alpha$ for $\norm{u}=\rho$. Take $\varepsilon>0$ so small that
\begin{equation}\label{eq:epschoice}
\varepsilon<\bn^*-\bz^*,\qquad
\frac{\varepsilon}{4}\norm{u_0}^4<\min\{\sigma_d,\alpha\}.
\end{equation}
For every $b\in[\kap,\bz^*+\varepsilon)$, the fixed endpoint $u_0$ has energy below $\alpha$. Define
\[
\Gamma=\{\gamma\in C([0,1],H):\gamma(0)=0,\ \gamma(1)=u_0\},
\qquad
c_b=\inf_{\gamma\in\Gamma}\max_{s\in[0,1]}J_b^+(\gamma(s)).
\]
For every $\gamma\in\Gamma$,
\[
\norm{\gamma(0)}=0<\rho<\norm{\gamma(1)}
\quad\Longrightarrow\quad
\max_{s\in[0,1]}J_b^+(\gamma(s))\ge\alpha,
\qquad c_b\ge\alpha.
\]
Since $\max\{J_b^+(0),J_b^+(u_0)\}<\alpha\le c_b$, the endpoints remain fixed in the usual deformation
argument. Arguing as in the proof of the mountain pass theorem \cite[Theorem~2.1]{AR}, we obtain a sequence
$\{v_n\}$ such that
\[
J_b^+(v_n)\to c_b,\qquad (J_b^+)'(v_n)\to0\text{ in }H^{-1}.
\]
By Lemma~\ref{lem:positive}, up to a subsequence,
\[
v_n\to v_b\text{ in }H,\quad
(J_b^+)'(v_b)=0,\quad J_b(v_b)=c_b\ge\alpha>0,\quad v_b>0.
\]
In each of the three ranges considered above,
\[
J_b(u_b)\le J_b^+(u_0)<\alpha\le J_b(v_b).
\]
In particular, $u_b$ and $v_b$ are distinct.

\medskip\noindent\textit{Case 2. $\kap-\delta<b<\kap$.}

By \eqref{eq:H} and \eqref{eq:negative}, choose $\varphi\ge0$ such that $J_\kap(\varphi)<0$, and set
\[
M=\max_{0\le t\le1}J_\kap(t\varphi).
\]
Let $\rho,\alpha>0$ be as in Lemma~\ref{lem:small}. The same estimate holds for $J_b^+$, so that
$\norm{\varphi}>\rho$ and $M\ge\alpha$. Since both $J_\kap$ and $J_\kap^+$ are coercive, we may choose
$R>\norm{\varphi}$ such that
\begin{equation}\label{eq:largesphere}
\inf_{\norm{u}=R}J_\kap(u)>M+2,
\qquad
\inf_{\norm{u}=R}J_\kap^+(u)>M+2.
\end{equation}
Fix
\begin{equation}\label{eq:deltachoice}
0<\delta<\min\left\{\frac\kap2,\frac1{2R^2},\frac4{R^4}\right\}.
\end{equation}
The choices of $\varphi$, $R$ and $\delta$ depend only on $\Om$. Fix $b\in(\kap-\delta,\kap)$. For $F_b=J_b$
or $F_b=J_b^+$, we have
\[
F_b(u)=F_\kap(u)-\frac{\kap-b}{4}\norm{u}^4.
\]
It follows from \eqref{eq:largesphere}--\eqref{eq:deltachoice} that
\begin{equation}\label{eq:leftgeometry}
\inf_{\norm{u}=R}F_b(u)>M+1,
\qquad F_b(\varphi)<0,
\qquad \max_{0\le t\le1}F_b(t\varphi)\le M.
\end{equation}

By \eqref{eq:deltachoice},
\[
(\kap-b)R^2<\delta R^2<\frac12.
\]
We first minimize $J_b$ on $\overline B_R$. Fix $q\in(2,4)$. Arguing as in \eqref{eq:barrier}, we obtain
\[
J_b(u)\ge-\frac{\kap}{4}R^4-C_qR^q\qquad(u\in\overline B_R).
\]
Hence $m_R:=\inf_{\overline B_R}J_b>-\infty$. Let $\{w_n\}\subset\overline B_R$ be a minimizing sequence. By
Lemma~\ref{lem:ball}, up to a subsequence,
\[
\begin{aligned}
w_n&\rightharpoonup w\text{ in }H,\qquad
\norm{w}\le\liminf_n\norm{w_n}\le R,\\
m_R&\le J_b(w)\le\liminf_nJ_b(w_n)=m_R.
\end{aligned}
\]
Set $u_b=|w|$. Since
\[
\nabla|w|=\operatorname{sgn}(w)\nabla w\quad\text{a.e.},\qquad
\nabla w=0\quad\text{a.e. on }\{w=0\},
\]
the four integrals in \eqref{eq:ABCD} are unchanged by $w\mapsto|w|$. Hence
\[
u_b\in\overline B_R,\qquad u_b\ge0,\qquad
\norm{u_b}=\norm{w},\qquad J_b(u_b)=J_b(w)=m_R.
\]
Comparing this minimum with the boundary values in \eqref{eq:leftgeometry}, we find
\[
J_b(u_b)=\min_{\overline B_R}J_b
\le J_b(\varphi)<0<M+1<\inf_{\norm{u}=R}J_b(u).
\]
Since $J_b(0)=0$,
\[
0<\norm{u_b}<R,\qquad J_b'(u_b)=0,\qquad u_b>0\text{ in }\Om
\]
by Lemma~\ref{lem:positive}. Since $u_b\in B_R$, it is a local minimizer of $J_b$ in $H$. It cannot be a
global minimizer, since $\inf_HJ_b=-\infty$ by Proposition~\ref{prop:below}.

To obtain the mountain pass solution, we put $F=J_b^+$ and define
\begin{equation}\label{eq:leftminimax}
\begin{aligned}
\Gamma_{\varphi}&=\{\gamma\in C([0,1],H):\gamma(0)=0,\ \gamma(1)=\varphi\},\\
c_b&=\inf_{\gamma\in\Gamma_{\varphi}}\max_{t\in[0,1]}F(\gamma(t)).
\end{aligned}
\end{equation}
Every path in $\Gamma_\varphi$ meets the sphere $\norm{u}=\rho$, and the segment $t\mapsto t\varphi$ belongs
to $\Gamma_\varphi$. Hence
\[
\alpha\le c_b\le\max_{0\le t\le1}F(t\varphi)\le M.
\]
Let $\Gamma_{\varphi,R}=\{\gamma\in\Gamma_{\varphi}:\gamma([0,1])\subset B_R\}$.
By \eqref{eq:leftgeometry},
\[
\gamma\in\Gamma_{\varphi}\setminus\Gamma_{\varphi,R}
\quad\Longrightarrow\quad
\max_tF(\gamma(t))\ge\inf_{\norm{u}=R}F(u)>M+1.
\]
We can therefore restrict the infimum in \eqref{eq:leftminimax} to paths in $B_R$. In other words,
\[
c_b=\inf_{\gamma\in\Gamma_{\varphi,R}}\max_{t\in[0,1]}F(\gamma(t)).
\]

To apply Lemma~\ref{lem:ball}, we still have to find a Palais--Smale sequence at level $c_b$ contained in
$B_R$. The preceding equality concerns the paths only. A deformation in the whole space $H$ need not leave
$B_R$ invariant. We shall show that the deformation can be carried out inside $B_R$.

By Lemma~\ref{lem:log} and the Sobolev inequality,
\[
L_R:=\sup_{\norm{u}\le R}\norm{F'(u)}_{H^{-1}}<\infty,
\qquad |F(u)-F(v)|\le L_R\norm{u-v}\quad(u,v\in\overline B_R).
\]
Choose $0<h<R$ with $L_Rh<1/2$. For $R-h\le\norm{u}\le R$, set $\widehat u=Ru/\norm{u}$. Then
\[
\norm{u-\widehat u}=R-\norm{u}\le h,
\qquad F(u)\ge F(\widehat u)-L_Rh>M+\frac12.
\]

Suppose, by contradiction, that there is no Palais--Smale sequence for $F$ at level $c_b$ in $B_R$. Then
there exist $a,\eta>0$ such that
\[
\norm{F'(u)}_{H^{-1}}\ge a
\quad\text{if }u\in B_R,\ |F(u)-c_b|\le2\eta,
\qquad 2\eta<\min\{\alpha,1/2\}.
\]
Since $c_b\le M$ and $2\eta<1/2$, the estimate on the annulus $R-h\le\norm{u}\le R$ implies that
\[
\{u\in B_R:|F(u)-c_b|\le2\eta\}\subset B_{R-h}.
\]
We may therefore take the pseudogradient vector field to be zero near $\partial B_R$. Adapting the
deformation in \cite[Lemma~1.3]{AR} to this energy range, we obtain a continuous map $\Phi:B_R\to B_R$ such
that
\[
\begin{aligned}
\Phi(0)&=0,\qquad \Phi(\varphi)=\varphi,\qquad F(\Phi(u))\le F(u),\\
F(u)\le c_b+\eta&\quad\Longrightarrow\quad F(\Phi(u))\le c_b-\eta.
\end{aligned}
\]
Choose $\gamma\in\Gamma_{\varphi,R}$ with $\max_tF(\gamma(t))\le c_b+\eta$. Then
\[
\Phi\circ\gamma\in\Gamma_{\varphi,R},\qquad
c_b\le\max_tF(\Phi(\gamma(t)))\le c_b-\eta,
\]
which is impossible. We have thus found a sequence $\{v_n\}\subset B_R$ such that
\[
F(v_n)\to c_b,\qquad F'(v_n)\to0\text{ in }H^{-1}.
\]

We can now apply Lemma~\ref{lem:ball} and pass to a subsequence to obtain
\[
v_n\to v_b\text{ in }H,\qquad (J_b^+)'(v_b)=0,
\qquad J_b^+(v_b)=c_b\ge\alpha>0.
\]
By Lemma~\ref{lem:positive},
\[
v_b>0,\qquad J_b'(v_b)=0,\qquad J_b(u_b)<0<J_b(v_b)=c_b.
\]
\par\medskip\noindent\textit{Identification of the mountain pass level in both cases.} Let $\varphi_b=u_0$
in Case 1 and $\varphi_b=\varphi$ in Case 2. In either case $\varphi_b\ge0$ and
\[
v_b>0,\qquad J_b'(v_b)=0,\qquad J_b(v_b)=J_b^+(v_b)=c_b,
\]
where $c_b$ is the mountain pass level of $J_b^+$ for paths joining $0$ to $\varphi_b$. We show that the
same level is obtained for $J_b$. Set
\[
\begin{aligned}
\Gamma_b&=\{\gamma\in C([0,1],H):\gamma(0)=0,\ \gamma(1)=\varphi_b\},\\
\Gamma_b^+&=\{\gamma\in\Gamma_b:\gamma(t)\ge0\text{ a.e. in }\Om
\text{ for all }t\in[0,1]\},
\end{aligned}
\]
and write
\[
c_b=\inf_{\gamma\in\Gamma_b}\max_{t\in[0,1]}J_b^+(\gamma(t)),\qquad
m_b=\inf_{\gamma\in\Gamma_b}\max_{t\in[0,1]}J_b(\gamma(t)).
\]
Although the two functionals agree at $v_b$, a path joining $0$ to $\varphi_b$ may contain sign-changing
functions. We therefore compare the maxima along the paths before taking the infima.

Fix $\gamma\in\Gamma_b$ and define
\[
\widetilde\gamma(t)=|\gamma(t)|,\qquad
\widehat\gamma(t)=\gamma(t)^+,\qquad t\in[0,1].
\]
Both paths are continuous in $H$. Since $\varphi_b\ge0$,
\[
\begin{aligned}
\widetilde\gamma(0)&=\widehat\gamma(0)=0,\\
\widetilde\gamma(1)&=|\varphi_b|=\varphi_b=\varphi_b^+=\widehat\gamma(1).
\end{aligned}
\]
Hence $\widetilde\gamma,\widehat\gamma\in\Gamma_b^+\subset\Gamma_b$.

Since taking absolute values leaves all four integrals in \eqref{eq:ABCD} unchanged, we have
\[
J_b^+(|u|)=J_b(|u|)=J_b(u)\qquad(u\in H),
\]
and
\[
\begin{aligned}
c_b&\le\max_{t\in[0,1]}J_b^+(\widetilde\gamma(t))\\
&=\max_{t\in[0,1]}J_b(|\gamma(t)|)
=\max_{t\in[0,1]}J_b(\gamma(t)).
\end{aligned}
\]
Taking the infimum over $\gamma\in\Gamma_b$, we obtain $c_b\le m_b$.

To prove the reverse inequality, we deduce from \eqref{eq:truncidentity} that
\[
\begin{aligned}
J_b^+(u)-J_b^+(u^+)
&=\frac12\norm{u^-}^2
+\frac b4\bigl(2\norm{u^+}^2\norm{u^-}^2+\norm{u^-}^4\bigr)\ge0,\\
J_b(u^+)&=J_b^+(u^+).
\end{aligned}
\]
Consequently,
\[
\begin{aligned}
m_b&\le\max_{t\in[0,1]}J_b(\widehat\gamma(t))\\
&=\max_{t\in[0,1]}J_b^+(\gamma(t)^+)
\le\max_{t\in[0,1]}J_b^+(\gamma(t)).
\end{aligned}
\]
Taking the infimum once more, we find $m_b\le c_b$. Consequently,
\[
m_b=c_b=J_b(v_b),\qquad J_b'(v_b)=0.
\]
Thus $v_b$ is a mountain pass critical point of $J_b$ with respect to $\Gamma_b$.

With $\varepsilon$ and $\delta$ chosen in \eqref{eq:epschoice} and \eqref{eq:deltachoice}, respectively, all
the assertions follow. The proof is complete.
\end{proof}

\subsection{A mountain pass solution for small stiffness}\label{sec:smallb}

The restriction $(\kap-b)R^2<1$ in Lemma~\ref{lem:ball} limits the choice of $R$ when $b$ is small. We shall
obtain a bound independent of $b$ by truncating the Kirchhoff term and comparing the mountain pass level
with that of the semilinear problem.

We first examine the behavior of $J_b$ along a ray through a nonzero critical point. Since $s^{-2}\ln s$
attains its maximum on $(0,\infty)$ at $s=\sqrt e$, we have
\begin{equation}\label{eq:smallb-log}
\mathcal C(u)\le\frac{\mathcal D(u)}{2e}\qquad(u\in H).
\end{equation}

\begin{lemma}\label{lem:smallb-ray}
Let $b>0$ and let $w\ne0$ be a critical point of $J_b$. If $b\mathcal A(w)\le 2e$, the map $t\mapsto J_b(tw)$ has a unique critical
point on $(0,\infty)$, a strict maximum at $t=1$. Every nonzero local minimizer of $J_b$ satisfies $b\mathcal A(w)>2e$.
\end{lemma}

\begin{proof}
Abbreviate the four integrals at $w$ as in Section~\ref{sec:fibers}, and set $K=b\mathcal A^2-\mathcal D$. By \eqref{eq:nehari} and \eqref{eq:fiberder},
\[
\mathcal A+K=\mathcal C,\qquad
\frac1t\frac{d}{dt}J_b(tw)=\mathcal A-\mathcal C-\mathcal B\ln t+Kt^2.
\]
If $K>0$, then
\[
\mathcal A<\mathcal C\le\frac{\mathcal D}{2e}<\frac{b\mathcal A^2}{2e}.
\]
Thus $K\le0$ whenever $b\mathcal A\le2e$. In this case the right-hand side of the second identity decreases
strictly from $+\infty$ to $-\infty$ and vanishes at $t=1$. On the other hand, if $w$ is a local minimizer,
then
\[
0\le\left.\frac{d^2}{dt^2}J_b(tw)\right|_{t=1}=2K-\mathcal B.
\]
Since $\mathcal B>0$, we must have $K>0$, whence $b\mathcal A>2e$.
\end{proof}

\begin{proof}[Proof of Theorem~\ref{thm:smallb}]
We divide the proof into five steps. For a functional $F$ with $F(0)=0$, write
\[
\Gamma(F)=\{\gamma\in C([0,1],H):\gamma(0)=0,\ F(\gamma(1))<0\},
\qquad c(F)=\inf_{\gamma\in\Gamma(F)}\max_{0\le t\le1}F(\gamma(t)).
\]
\par\smallskip\noindent\textit{Step~1. Choose a truncation and a path with maximum energy below $S^2/4$.}\par\nobreak\noindent
Let $J_0^+$ be the functional in \eqref{eq:positivefunctional} with $b=0$. Taking $\lambda=0$ and $\mu=1/2$
in \cite[Lemma~3.5]{DHPZ}, we can choose a path $\gamma_0\in\Gamma(J_0^+)$ and a number $m$ such that
\begin{equation}\label{eq:smallb-path}
\max_{0\le t\le1}J_0^+(\gamma_0(t))<m<\frac{S^2}{4}.
\end{equation}
%Indeed, $\mu u\ln u^2=u\ln u$ for $u>0$ with this choice of $\mu$.

Fix $R>(1+1/(2e))(4m+1)$. We truncate the Kirchhoff term by setting, for $s\ge0$,
\[
H_R(s)=\begin{cases}s^2,&0\le s\le R,\\2Rs-R^2,&s>R,\end{cases}
\qquad F_{b,R}(u)=J_0^+(u)+\frac b4H_R(\mathcal A(u)).
\]
Then $H_R\in C^1$, and
\[
\begin{aligned}
0\le H_R(s)&\le s^2,& H_R'(s)&=2\min\{s,R\},\\
sH_R'(s)-H_R(s)&=\min\{s^2,R^2\}.&&
\end{aligned}
\]
Differentiating $F_{b,R}$ in the direction $v\in H$, we obtain
\[
\ip{F_{b,R}'(u)}v
=(1+b\min\{\mathcal A(u),R\})\int\nabla u\cdot\nabla v
-\int(u^+\ln u^++(u^+)^3)v.
\]
Consequently,
\[
\mathcal A(u)<R\quad\Longrightarrow\quad
F_{b,R}(u)=J_b^+(u),\qquad F_{b,R}'(u)=(J_b^+)'(u),
\]
so it suffices to find a critical point $u$ of $F_{b,R}$ with $\norm{u}<\sqrt R$ and then identify its
energy.

%Here $R$ bounds $\mathcal A(u)=\norm{u}^2$, so the corresponding norm bound is $\sqrt R$.

We next choose $b_0$ so that the same path can be used for all $0<b<b_0$. For any sequence
$\{t_n\}\subset[0,1]$, the compactness of $[0,1]$ and the continuity of $\gamma_0$ imply that, up to a
subsequence,
\[
t_{n_j}\to t_*\in[0,1],\qquad
\norm{\gamma_0(t_{n_j})-\gamma_0(t_*)}\to0.
\]
Thus $\gamma_0([0,1])$ is compact in $H$. Since $u\mapsto\mathcal A(u)^2$ is continuous,
\[
K_0:=\max_{0\le t\le1}\mathcal A(\gamma_0(t))^2<\infty.
\]
By \eqref{eq:smallb-path},
\[
\epsilon_0:=-J_0^+(\gamma_0(1))>0,\qquad
\eta_0:=m-\max_{0\le t\le1}J_0^+(\gamma_0(t))>0.
\]
Moreover,
\[
0\le F_{b,R}(\gamma_0(t))-J_0^+(\gamma_0(t))
\le\frac b4\mathcal A(\gamma_0(t))^2\le\frac b4K_0.
\]
With $R$ fixed, choose $b_0\in(0,\kap)$ so small that
\[
\frac{b_0K_0}{4}<\min\{\epsilon_0,\eta_0\},\qquad
b_0R<2e,\qquad b_0R^2<\min\{1,S^2-4m\}.
\]
Then for every $0<b<b_0$,
\begin{equation}\label{eq:smallb-choices}
\begin{aligned}
 bR&<2e,\qquad bR^2<\min\{1,S^2-4m\},\\
 F_{b,R}(\gamma_0(1))&<0,\qquad \max_tF_{b,R}(\gamma_0(t))<m.
\end{aligned}
\end{equation}
\par\smallskip\noindent\textit{Step~2. Construct a Palais--Smale sequence for $F_{b,R}$.}\par\nobreak\noindent
Fix $b\in(0,b_0)$ and write $F=F_{b,R}$ and $c=c(F)$. Since $F\ge J_0^+$, it follows from \eqref{eq:barrier}
applied to $J_0^+$ that $F>0$ for $0<\norm{u}\le\rho$ and $F\ge\alpha$ for $\norm{u}=\rho$. Every path in
$\Gamma(F)$ crosses this sphere. Hence
\[
0<\alpha\le c\le\max_t F(\gamma_0(t))<m .
\]

The endpoint in the definition of $\Gamma(F)$ may vary with the path. To apply the deformation argument with
fixed endpoints, choose $\gamma_n\in\Gamma(F)$ such that $\max_tF(\gamma_n(t))<c+1/n$ and put
$\varphi_n=\gamma_n(1)$. For each $n$, define
\[
\begin{aligned}
\Gamma_n&=\{\gamma\in C([0,1],H):\gamma(0)=0,\ \gamma(1)=\varphi_n\},\\
c_n&=\inf_{\gamma\in\Gamma_n}\max_{t\in[0,1]}F(\gamma(t)).
\end{aligned}
\]
Since $F(\varphi_n)<0$, we have $\Gamma_n\subset\Gamma(F)$ and
\[
c\le c_n\le\max_tF(\gamma_n(t))<c+1/n.
\]
Since $c_n\ge c>\max\{F(0),F(\varphi_n)\}$, we may use the deformation argument in the proof of
\cite[Theorem~2.1]{AR} with these fixed endpoints. Thus we can find $z_n\in H$ such that
\[
|F(z_n)-c_n|<1/n,\qquad \norm{F'(z_n)}_{H^{-1}}<1/n.
\]
In particular, $|F(z_n)-c|<2/n$ and $F'(z_n)\to0$.

\par\smallskip\noindent\textit{Step~3. Prove that $\limsup_n\mathcal A(z_n)<R$.}\par\nobreak\noindent
Set $s_n=\mathcal A(z_n)$ and $r_n=\ip{F'(z_n)}{z_n}$. As we do not yet know whether $\{z_n\}$ is bounded,
we keep $r_n$ in the following estimates. For the integrals of $z_n^+$ write
\[
(\mathcal B_n,\mathcal C_n,\mathcal D_n)
=\bigl(\mathcal B(z_n^+),\mathcal C(z_n^+),\mathcal D(z_n^+)\bigr).
\]
By the definition of $F$,
\[
\begin{aligned}
F(z_n)&=\frac12s_n+\frac b4H_R(s_n)-\frac14\mathcal D_n
-\frac12\mathcal C_n+\frac14\mathcal B_n,\\
r_n&=s_n+\frac b2s_nH_R'(s_n)-\mathcal C_n-\mathcal D_n,\\
4F(z_n)-2r_n
&=\mathcal B_n+\mathcal D_n-b\bigl(s_nH_R'(s_n)-H_R(s_n)\bigr).
\end{aligned}
\]
Computing $4F(z_n)-2r_n$ and using $sH_R'(s)-H_R(s)=\min\{s^2,R^2\}$, we obtain
\begin{equation}\label{eq:smallb-bounds}
\begin{aligned}
 |r_n|&\le \sqrt{s_n}/n,\\
 \mathcal B_n+\mathcal D_n
 &=4F(z_n)-2r_n+b\min\{s_n^2,R^2\},\\
 (1+b\min\{s_n,R\})s_n&=\mathcal C_n+\mathcal D_n+r_n.
\end{aligned}
\end{equation}
The term involving $b$ in the second identity is bounded by $bR^2$. In view of \eqref{eq:smallb-log},
\[
\begin{aligned}
s_n&\le(1+b\min\{s_n,R\})s_n=\mathcal C_n+\mathcal D_n+r_n\\
&\le\left(1+\frac1{2e}\right)\mathcal D_n+|r_n|\\
&\le\left(1+\frac1{2e}\right)\bigl(4F(z_n)+bR^2+2|r_n|\bigr)+|r_n|.
\end{aligned}
\]
Since $F(z_n)\to c$ and $|r_n|\le\sqrt{s_n}/n$, there is a constant $C>0$, independent of $n$, such that
\[
s_n\le C+\frac Cn\sqrt{s_n},\qquad
\sqrt{s_n}\le\frac{C/n+\sqrt{C^2/n^2+4C}}2\le C_1.
\]
Consequently,
\[
\sup_n s_n\le C_1^2,\qquad |r_n|\le C_1/n\longrightarrow0.
\]
Taking the upper limit in the estimate for $s_n$ and recalling that $c<m$ and $bR^2<1$, we conclude that
\begin{equation}\label{eq:smallb-removal}
\begin{aligned}
\limsup_n s_n&\le\left(1+\frac1{2e}\right)(4c+bR^2)\\
&<\left(1+\frac1{2e}\right)(4m+1)<R.
\end{aligned}
\end{equation}
Thus for all sufficiently large $n$, $F(z_n)=J_b^+(z_n)$ and $F'(z_n)=(J_b^+)'(z_n)$. In particular,
$\{z_n\}$ is a bounded Palais--Smale sequence for $J_b^+$ and
$(1+\norm{z_n})\norm{(J_b^+)'(z_n)}_{H^{-1}}\to0$.

\par\smallskip\noindent\textit{Step~4. Prove strong convergence in $H$ up to a subsequence.}\par\nobreak\noindent
Passing to a subsequence, we may assume that $z_n\rightharpoonup v$ in $H$. Taking $z_n^-$ as a test
function, we have
\[
(1+bs_n)\norm{z_n^-}^2=-\ip{(J_b^+)'(z_n)}{z_n^-}=o(1).
\]
Hence $z_n^-\to0$ in $H$ and $v\ge0$. By Lemma~\ref{lem:log} and the Sobolev inequality,
\[
\begin{aligned}
\norm{J_b'(z_n)-(J_b^+)'(z_n)}_{H^{-1}}
&\le\norm{z_n^-\ln z_n^-}_{H^{-1}}+C\norm{z_n^-}_4^3\to0,\\
J_b'(z_n)&\to0.
\end{aligned}
\]
Set $w_n=z_n-v$ and, after taking a subsequence, put
\[
\ell=\lim_n\norm{w_n}^2,\qquad d=\lim_n\int|w_n|^4.
\]
As in the proof of Lemma~\ref{lem:ps}, we have
\[
\begin{aligned}
s_n&\to\mathcal A(v)+\ell,&
\int\nabla z_n\cdot\nabla w_n&\to\ell,\\
\int z_n\ln|z_n|w_n&\to0,&
\int z_n^3w_n&\to d.
\end{aligned}
\]
Testing $J_b'(z_n)$ with $w_n$ and passing to the limit, we obtain
\[
d=(1+b(\mathcal A(v)+\ell))\ell,\qquad d\le S^{-2}\ell^2.
\]
We claim that $\ell=0$. Otherwise,
\[
\ell\le d\le S^{-2}\ell^2
\quad\Longrightarrow\quad\ell\ge S^2,\qquad d\ge S^2.
\] On the other hand, since $z_n^-\to0$ in $H$, it follows from Lemma~\ref{lem:log} and the Br\'ezis--Lieb
lemma \cite{BL} that $\mathcal B_n\to\mathcal B(v)$ and $\mathcal D_n\to\mathcal D(v)+d$. Using
\eqref{eq:smallb-bounds}--\eqref{eq:smallb-removal} and the choice $bR^2<S^2-4m$, we arrive at
\[
4c=\mathcal B(v)+\mathcal D(v)+d-b\lim_n s_n^2
\ge d-bR^2\ge S^2-bR^2>4m,
\]
contrary to $c<m$. This proves our claim. Therefore $z_n\to v$ in $H$ and
\[
(J_b^+)'(v)=0,\qquad J_b(v)=J_b^+(v)=c>0,\qquad \mathcal A(v)<R .
\]
Since $c>0$, we have $v\ne0$. By Lemma~\ref{lem:positive}, $v>0$ in $\Om$ and $J_b'(v)=0$.

\par\smallskip\noindent\textit{Step~5. Show that $J_b(v)=c(J_b)$.}\par\nobreak\noindent
We have proved that $J_b(v)=c(F)$. To compare the two mountain pass levels, we first observe that for every
$w\in H$,
\[
F(|w|)=J_b(w)-\frac b4\bigl(\mathcal A(w)^2-H_R(\mathcal A(w))\bigr)\le J_b(w).
\]
If $\gamma\in\Gamma(J_b)$, then by the continuity of $w\mapsto |w|$,
\[
|\gamma|\in C([0,1],H),\qquad |\gamma|(0)=0,\qquad
F(|\gamma|(1))\le J_b(\gamma(1))<0.
\]
Hence $|\gamma|\in\Gamma(F)$ and
\[
c(F)\le\max_tF(|\gamma(t)|)\le\max_tJ_b(\gamma(t)),
\qquad c(F)\le c(J_b).
\]
For the reverse inequality we use the ray through $v$. Since $b\mathcal A(v)<bR<2e$ by
\eqref{eq:smallb-choices}, we know from the proof of Lemma~\ref{lem:smallb-ray} that $K=b\mathcal
A(v)^2-\mathcal D(v)\le0$. Put
\[
g(t)=\frac1t\frac{d}{dt}J_b(tv)
=\mathcal A(v)-\mathcal C(v)-\mathcal B(v)\ln t+Kt^2.
\]
Since $v\ne0$ and $J_b'(v)=0$,
\[
g(1)=0,\qquad g'(t)=-\frac{\mathcal B(v)}t+2Kt<0,
\qquad\max_{t>0}J_b(tv)=J_b(v).
\]
Moreover, by \eqref{eq:fiberenergy},
\[
J_b(tv)=\frac K4t^4-\frac{\mathcal B(v)}2t^2\ln t+O(t^2)\to-\infty,
\]
even when $K=0$. Choose $T>1$ such that $J_b(Tv)<0$ and set $\gamma_v(s)=sTv$ for $s\in[0,1]$. Then
\[
\gamma_v\in\Gamma(J_b),\qquad
c(J_b)\le\max_{0\le t\le T}J_b(tv)=J_b(v)=c(F)\le c(J_b).
\]
Taking $v_b=v$, we obtain $J_b(v_b)=c(J_b)>0$. The estimate for nonzero local minimizers follows from
Lemma~\ref{lem:smallb-ray}.
The proof is complete.
\end{proof}

\subsection{The limit as the stiffness tends to zero}\label{subsec:limit}

For $N=4$, $\lambda=0$ and $\mu=1/2$, the functional $I$ in \cite[(1.5)]{DHPZ} coincides with $J_0^+$.
Moreover, by \eqref{eq:energy} and \eqref{eq:positivefunctional},
\begin{equation}\label{eq:localpositive}
J_0^+(u)=J_0(u),\qquad (J_0^+)'(u)=J_0'(u)
\quad\text{for all }u\in H\text{ with }u\ge0.
\end{equation}

\begin{proof}[Proof of Theorem~\ref{thm:limit}]
\textit{Step~1. Prove that $c_b\to c_0$ as $b\to0^+$.}\par\nobreak\noindent
The estimate \eqref{eq:barrier} remains valid for $b=0$. Since $u\mapsto |u|$ and $u\mapsto u^+$ are
continuous in $H$ and
\[
J_0^+(|u|)=J_0(u),\qquad J_0(u^+)=J_0^+(u^+)\le J_0^+(u),
\]
we can pass from paths for $J_0$ to paths for $J_0^+$ and conversely, without increasing the maximum energy.
Hence $c_0=c(J_0^+)$. By \eqref{eq:smallb-path},
\begin{equation}\label{eq:locallevel}
0<c_0=c(J_0^+)<\frac{S^2}{4}.
\end{equation}

Since $J_b\ge J_0$ and $\Gamma(J_b)\subset\Gamma(J_0)$, we have $c_b\ge c_0$. The same comparison for two
positive parameters shows that $c_b$ is nondecreasing in $b$. To prove that $c_b\downarrow c_0$ as
$b\downarrow0$, it remains to estimate $c_b$ from above.
For $\epsilon>0$, choose $\gamma_\epsilon\in\Gamma(J_0)$ such that
\[
\max_tJ_0(\gamma_\epsilon(t))\le c_0+\epsilon,
\qquad
M_\epsilon=\max_t\mathcal A(\gamma_\epsilon(t))^2<\infty.
\]
Set $a_\epsilon=-J_0(\gamma_\epsilon(1))>0$. As in Step 1 of the proof of Theorem~\ref{thm:smallb}, the
image of $\gamma_\epsilon$ is compact in $H$, so that $M_\epsilon<\infty$. If $0<b<4a_\epsilon/M_\epsilon$,
then
\[
J_b(\gamma_\epsilon(1))\le-a_\epsilon+\frac b4M_\epsilon<0,
\qquad\gamma_\epsilon\in\Gamma(J_b).
\]
Consequently,
\[
c_0\le c_b\le\max_tJ_b(\gamma_\epsilon(t))
\le c_0+\epsilon+\frac b4M_\epsilon.
\]
Letting first $b\to0^+$ and then $\epsilon\to0^+$, we obtain
\begin{equation}\label{eq:levelconvergence}
c_b\to c_0.
\end{equation}

\par\smallskip\noindent\textit{Step~2. Prove subsequential convergence to positive ground states and compactness of $\mathcal G_0$.}\par\nobreak\noindent
Let $b_n\to0^+$ be arbitrary and write $v_n=v_{b_n}$. By Theorem~\ref{thm:smallb},
\[
\sup_n\mathcal A(v_n)\le R,\qquad
J_{b_n}'(v_n)=0,\qquad J_{b_n}(v_n)=c_{b_n}.
\]
It follows that
\begin{equation}\label{eq:localpssequence}
\begin{aligned}
J_0(v_n)&=c_{b_n}-\frac{b_n}{4}\mathcal A(v_n)^2\to c_0,\\
\norm{J_0'(v_n)}_{H^{-1}}
&=b_n\mathcal A(v_n)^{3/2}\to0.
\end{aligned}
\end{equation}
Since $v_n>0$, we deduce from \eqref{eq:localpositive} and \eqref{eq:localpssequence} that $\{v_n\}$ is a
Palais--Smale sequence for $J_0^+$ at level $c_0$.
In view of \eqref{eq:locallevel}, we may apply \cite[Lemma~2.4]{DHPZ} to find a subsequence, still denoted
by $\{v_n\}$, and $v_0\in H$ such that
\begin{equation}\label{eq:limitstrong}
v_n\to v_0\text{ in }H,\qquad
J_0'(v_0)=0,\qquad J_0(v_0)=c_0>0.
\end{equation}
The limit $v_0$ is nonnegative since $v_n>0$, and it is nonzero since $J_0(v_0)=c_0>0$. Arguing as in the
proof of Lemma~\ref{lem:positive} with $a=1$, we obtain $v_0>0$ in $\Om$. Thus $\mathcal G_0\ne\varnothing$.

We next show that $c_0$ is the least energy among all nonzero critical points of $J_0$. For any such
critical point $v$, it follows from \eqref{eq:fiberder} that
\[
\begin{aligned}
\frac1t\frac{d}{dt}J_0(tv)
&=\mathcal A(v)-\mathcal C(v)-\mathcal B(v)\ln t-\mathcal D(v)t^2,\\
\frac{d}{dt}\left(\frac1t\frac{d}{dt}J_0(tv)\right)
&=-\frac{\mathcal B(v)}t-2\mathcal D(v)t<0.
\end{aligned}
\]
The first expression vanishes at $t=1$ and is strictly decreasing in $t$. Since $J_0(tv)\to-\infty$ as
$t\to\infty$,
\begin{equation}\label{eq:localground}
c_0\le\max_{t>0}J_0(tv)=J_0(v),\qquad
c_0=\inf\{J_0(v):v\in H\setminus\{0\},\ J_0'(v)=0\}.
\end{equation}
Hence each member of $\mathcal G_0$ is a positive mountain pass solution and a ground state.

For $v\in\mathcal G_0$, the critical point identities and \eqref{eq:smallb-log} imply
\[
\mathcal B(v)+\mathcal D(v)=4c_0,\qquad
\mathcal A(v)=\mathcal C(v)+\mathcal D(v)
\le\left(1+\frac1{2e}\right)\mathcal D(v)
\le4\left(1+\frac1{2e}\right)c_0.
\]
For any sequence $\{z_n\}\subset\mathcal G_0$,
\[
\sup_n\mathcal A(z_n)\le4\left(1+\frac1{2e}\right)c_0,\qquad
J_0(z_n)=c_0,\qquad J_0'(z_n)=0.
\]
Since $z_n>0$, we have $J_0^+(z_n)=c_0$ and $(J_0^+)'(z_n)=0$ by \eqref{eq:localpositive}.
Applying \cite[Lemma~2.4]{DHPZ} again, we find a subsequence and $z\in H$ such that
\[
z_n\to z\text{ in }H,\qquad z\ge0,\qquad
J_0'(z)=0,\qquad J_0(z)=c_0>0.
\]
As above, $z>0$ in $\Om$ and hence $z\in\mathcal G_0$. This proves the compactness of $\mathcal G_0$ in $H$.
By the continuity of $\mathcal A$ and the fact that $0\notin\mathcal G_0$,
\[
a_*=\min_{v\in\mathcal G_0}\mathcal A(v)>0,\qquad
\varnothing\ne\mathcal G_*=
\mathcal G_0\cap\mathcal A^{-1}(\{a_*\})\text{ is compact}.
\]
Since the sequence $b_n\to0^+$ was arbitrary and every limit in \eqref{eq:limitstrong} belongs to $\mathcal
G_0$, we have
\begin{equation}\label{eq:liminfA}
\liminf_{b\to0^+}\mathcal A(v_b)\ge a_*.
\end{equation}

We claim that $\mathcal A(v_b)\to a_*$. In view of \eqref{eq:liminfA}, it remains to show that
$\limsup_{b\to0^+}\mathcal A(v_b)\le a_*$. To this end, we estimate $c_b-c_0$ along two different rays.

\par\smallskip\noindent\textit{Step~3. Estimate $c_b$ from above along a ray through $v_*\in\mathcal G_*$.}\par\nobreak\noindent
Fix $v_*\in\mathcal G_*$ and denote the four integrals at $v_*$ by $\mathcal A_*,\mathcal B_*,\mathcal C_*$
and $\mathcal D_*$. Then $\mathcal A_*=a_*$ and $\mathcal A_*-\mathcal C_*=\mathcal D_*$ since
$J_0'(v_*)=0$. By \eqref{eq:fiberder},
\[
h(b,t):=\frac1t\frac{d}{dt}J_b(tv_*)
=\mathcal D_*-\mathcal B_*\ln t+(ba_*^2-\mathcal D_*)t^2.
\]
For $b>0$ sufficiently small, $ba_*^2<\mathcal D_*$ and
\[
h(b,1)=ba_*^2>0,\qquad
\partial_t h(b,t)=-\frac{\mathcal B_*}{t}+2(ba_*^2-\mathcal D_*)t<0
\quad(t>0).
\]
As $h(b,t)\to-\infty$ when $t\to\infty$, $h(b,\cdot)$ has a unique zero $t_b>1$ and
$J_b(t_bv_*)=\max_{t>0}J_b(tv_*)$. Since $h(0,1)=0$ and $\partial_t h(0,1)=-\mathcal B_*-2\mathcal D_*<0$,
it follows from the implicit function theorem that
\[
t_b=1-b\frac{\partial_b h(0,1)}{\partial_t h(0,1)}+O(b^2)
=1+\frac{ba_*^2}{\mathcal B_*+2\mathcal D_*}+O(b^2).
\]
Since $J_b(tv_*)\to-\infty$ as $t\to\infty$, we can choose $T_b>t_b$ such that
$J_b(T_bv_*)<0$. Thus $s\mapsto sT_bv_*$ belongs to $\Gamma(J_b)$.
Expanding $J_0(tv_*)$ at $t=1$ and using $J_0'(v_*)=0$ and $t_b-1=O(b)$, we obtain
\[
\begin{aligned}
J_0(t_bv_*)&=J_0(v_*)+(t_b-1)\ip{J_0'(v_*)}{v_*}+O((t_b-1)^2)
=c_0+O(b^2),\\
\frac b4\mathcal A(t_bv_*)^2&=\frac b4t_b^4a_*^2
=\frac b4a_*^2+O(b^2).
\end{aligned}
\]
It follows from \eqref{eq:smallb-main} that
\begin{equation}\label{eq:limitupper}
c_b\le J_b(t_bv_*)=c_0+\frac b4a_*^2+O(b^2).
\end{equation}

\par\smallskip\noindent\textit{Step~4. Estimate $c_b$ from below along the ray through $v_b$.}\par\nobreak\noindent
Write $\mathcal A_b=\mathcal A(v_b)$ and use the same convention for $\mathcal B_b,\mathcal C_b$ and
$\mathcal D_b$. Since
\[
J_0(v_b)=c_b-\frac b4\mathcal A_b^2,
\]
it suffices to prove that $J_0(v_b)\ge c_0-Cb^2$. Set $\psi_b(t)=J_0(tv_b)$. Since $v_b$ is a critical point
of $J_b$, we have $\psi_b'(1)=-b\mathcal A_b^2<0$. We shall estimate the difference between this maximum and
$\psi_b(1)$. From $J_b'(v_b)=0$ and $J_b(v_b)=c_b$, we obtain
\[
\begin{aligned}
\mathcal A_b+b\mathcal A_b^2&=\mathcal C_b+\mathcal D_b,\\
\mathcal B_b+\mathcal D_b
&=4J_b(v_b)-2\ip{J_b'(v_b)}{v_b}+b\mathcal A_b^2
=4c_b+b\mathcal A_b^2.
\end{aligned}
\]
Consequently, by \eqref{eq:fiberder},
\[
\begin{aligned}
q_b(t):=\frac{\psi_b'(t)}t
&=\mathcal A_b-\mathcal C_b-\mathcal B_b\ln t-\mathcal D_bt^2\\
&=-b\mathcal A_b^2-\mathcal B_b\ln t+\mathcal D_b(1-t^2).
\end{aligned}
\]
Since $q_b(0^+)=+\infty$, $q_b(1)=-b\mathcal A_b^2<0$ and $q_b'(t)=-\mathcal B_b/t-2\mathcal D_bt<0$, there
exists a unique $s_b\in(0,1)$ such that $q_b(s_b)=0$. It follows that $\psi_b$ attains its maximum at $s_b$
and
\begin{equation}\label{eq:limitprojection}
0<s_b<1,\qquad
-\mathcal B_b\ln s_b+\mathcal D_b(1-s_b^2)=b\mathcal A_b^2.
\end{equation}
Using $-\ln s\ge1-s$ and $1-s^2\ge1-s$ for $0<s<1$, we deduce from
\eqref{eq:limitprojection} that
\[
4c_0(1-s_b)\le(\mathcal B_b+\mathcal D_b)(1-s_b)
\le b\mathcal A_b^2\le bR^2,
\]
where we have used $c_b\ge c_0$ and $\mathcal A_b<R$. Hence $1-s_b=O(b)$ and
$s_b>1/2$ for all sufficiently small $b>0$.

We next bound $\psi_b''$ uniformly between $s_b$ and $1$. A direct calculation shows that
\[
\psi_b''(t)=-b\mathcal A_b^2-\mathcal B_b(1+\ln t)+\mathcal D_b(1-3t^2).
\]
For $1/2\le t\le1$, we have $|1+\ln t|\le1$ and $|1-3t^2|\le2$. Thus, by \eqref{eq:levelconvergence},
\[
|\psi_b''(t)|\le bR^2+2(\mathcal B_b+\mathcal D_b)
\le 8c_b+3bR^2\le C.
\]
Applying Taylor's formula at $t=1$ and recalling that $\psi_b'(1)=-b\mathcal A_b^2$, we find
$\xi_b\in(s_b,1)$ such that
\[
\begin{aligned}
0\le J_0(s_bv_b)-J_0(v_b)
&=b\mathcal A_b^2(1-s_b)+\frac12\psi_b''(\xi_b)(1-s_b)^2\\
&\le bR^2(1-s_b)+C(1-s_b)^2\le Cb^2.
\end{aligned}
\]
As $J_0(tv_b)\to-\infty$ when $t\to\infty$, we can take $T>s_b$ with $J_0(Tv_b)<0$.
Then $s\mapsto sTv_b$ belongs to $\Gamma(J_0)$ and its maximum energy is $J_0(s_bv_b)$. Hence
\begin{equation}\label{eq:limitlower}
c_0\le J_0(s_bv_b)\le c_b-\frac b4\mathcal A_b^2+Cb^2.
\end{equation}
Here $C$ is independent of the choice of the mountain pass solution $v_b$ in Theorem~\ref{thm:smallb}.

\par\smallskip\noindent\textit{Step~5. Derive the expansion of $c_b$ and show that every limit belongs to $\mathcal G_*$.}\par\nobreak\noindent
Combining \eqref{eq:limitupper} with \eqref{eq:limitlower} and dividing by $b$, we have
\[
\frac14\mathcal A_b^2-Cb
\le\frac{c_b-c_0}{b}
\le\frac14a_*^2+Cb.
\]
In particular, $\mathcal A_b^2\le a_*^2+8Cb$. This, together with \eqref{eq:liminfA}, implies
\[
a_*\le\liminf_{b\to0^+}\mathcal A_b
\le\limsup_{b\to0^+}\mathcal A_b\le a_*.
\]
Hence $\mathcal A(v_b)\to a_*$. Substituting this limit in the two-sided estimate above, we conclude that
\[
\lim_{b\to0^+}\frac{c_b-c_0}{b}=\frac14a_*^2,
\qquad c_b=c_0+\frac b4a_*^2+o(b).
\]
Along any subsequence for which \eqref{eq:limitstrong} holds, we have
\[
v_0\in\mathcal G_0,\qquad
\mathcal A(v_0)=\lim_{n\to\infty}\mathcal A(v_{b_n})=a_*.
\]
Hence $v_0\in\mathcal G_*$. If $\operatorname{dist}_H(v_b,\mathcal G_*)$ did not tend to zero,
there would be $\epsilon>0$ and $b_n\to0^+$ such that
\[
\operatorname{dist}_H(v_{b_n},\mathcal G_*)\ge\epsilon.
\]
By Step 2 and the preceding argument, a subsequence converges strongly in $H$ to some $v_0\in\mathcal G_*$.
This is impossible since
\[
\operatorname{dist}_H(v_{b_n},\mathcal G_*)\le\norm{v_{b_n}-v_0}\to0.
\]
The expansion of the Kirchhoff coefficient follows at once from $\mathcal A(v_b)\to a_*$. If $\mathcal
G_*=\{v_*\}$, then $\operatorname{dist}_H(v_b,\mathcal G_*)=\norm{v_b-v_*}\to0$. The proof is complete.
\end{proof}

\section{Nonexistence and the upper existence endpoint}\label{sec:nonexist}

\begin{proof}[Proof of Theorem~\ref{thm:nonexist}]
If $u\ne0$ is a weak solution, then $b=R(u)\le\bn^*$ by \eqref{eq:suprayleigh}. We first exclude equality.
Suppose that $b=\bn^*$. Then $u$ maximizes $R$ on $H\setminus\{0\}$. Since $R$ is of class $C^1$ on this
open set, we have $R'(u)=0$.

Put $k=b\mathcal A(u)>0$. Differentiating $R$ at $u$ and using $\mathcal C(u)+\mathcal D(u)-\mathcal
A(u)=b\mathcal A(u)^2$, we obtain
\[
\begin{aligned}
0=\mathcal A(u)^2\ip{R'(u)}v
&=\ip{\mathcal C'(u)+\mathcal D'(u)-\mathcal A'(u)}v
-2b\mathcal A(u)\ip{\mathcal A'(u)}v\\
&=\int(2u\ln|u|+u+4u^3)v-(2+4k)\int\nabla u\cdot\nabla v.
\end{aligned}
\]
We now compare this identity with the weak formulation of \eqref{eq:problem}. For every $v\in H$ we have
\begin{align}
(1+k)\int\nabla u\cdot\nabla v&=\int(u\ln|u|+u^3)v,\label{eq:twoEL1}\\
(2+4k)\int\nabla u\cdot\nabla v&=\int(2u\ln|u|+u+4u^3)v.\label{eq:twoEL2}
\end{align}
Subtracting twice \eqref{eq:twoEL1} from \eqref{eq:twoEL2}, we find
\[
2k\int\nabla u\cdot\nabla v=\int(u+2u^3)v.
\]
Multiplying \eqref{eq:twoEL1} by $2k$ and the last equality by $1+k$, we eliminate the gradient term and
obtain
\[
\int\bigl(2ku\ln|u|-2u^3-(1+k)u\bigr)v=0\qquad(v\in H).
\]
Since the coefficient of $v$ is locally integrable, we may take $v\in C_0^\infty(\Om)$ to conclude that
\[
u\big(2k\ln|u|-2u^2-(1+k)\big)=0\quad\text{a.e. in }\Om.
\]
On the set where $u\ne0$, $z=u^2$ must solve
\begin{equation}\label{eq:scalar}
k\ln z-2z-(1+k)=0,\qquad z>0.
\end{equation}
For $f(z)=k\ln z-2z-(1+k)$,
\[
f'(z)=\frac{k}{z}-2,\qquad f''(z)=-\frac{k}{z^2}<0,
\qquad \#\{z>0:f(z)=0\}\le2.
\]
Thus \eqref{eq:scalar} has at most two distinct positive roots. It follows that $u$ takes values in a finite
set $E\subset\R$ almost everywhere in $\Om$. Since the gradient of a Sobolev function vanishes almost
everywhere on each of its level sets, we have
\[
\nabla u=0\text{ a.e. on }\{u=c\}\quad(c\in E)
\quad\Longrightarrow\quad\nabla u=0\text{ a.e. in }\Om.
\]
By the zero trace and Poincar\'e's inequality,
\[
\norm{u}_2^2\le\lambda_1^{-1}\norm{\nabla u}_2^2=0,
\]
contrary to $u\ne0$. This argument requires neither the prior attainment of $\bn^*$ nor any assumption of
star-shapedness on $\Om$.

It remains to prove nonexistence in a left neighborhood of $\bn^*$ when $\bn^*>\kap$. If this were false, we
could choose $b_n$ and $u_n$ such that
\[
b_n\uparrow\bn^*,\qquad J_{b_n}'(u_n)=0,\qquad u_n\ne0.
\]
Fix $b_1\in(\kap,\bn^*)$. Since $b_n\in[b_1,\bn^*]$ for all sufficiently large $n$, we deduce from
Lemmas~\ref{lem:small} and \ref{lem:ps} that, up to a subsequence,
\[
r_*\le\norm{u_n}\le C,\qquad
u_n\to u\text{ in }H,\qquad \norm{u}\ge r_*.
\]
Moreover,
\[
\norm{J_{\bn^*}'(u_n)-J_{b_n}'(u_n)}_{H^{-1}}
\le|\bn^*-b_n|\norm{u_n}^3\to0.
\]
Passing to the limit, we obtain $J_{\bn^*}'(u)=0$ with $u\ne0$, in contradiction with the first part of the
proof.
\end{proof}

\begin{corollary}\label{cor:actual}
Under \eqref{eq:H}, define
\[
b_{\rm sol}=\sup\{b>\kap:\text{\eqref{eq:problem} has a nonzero weak solution}\}.
\]
Then $\bz^*<b_{\rm sol}<\bn^*$, and a nonzero weak solution exists at $b=b_{\rm sol}$. The analogous supremum restricted to
positive solutions is also attained by a positive solution and lies strictly between $\bz^*$ and $\bn^*$.
\end{corollary}

\begin{proof}
It follows from Theorems~\ref{thm:two} and \ref{thm:nonexist} that
\[
\bz^*<b_{\rm sol}<\bn^*.
\]
By the definition of $b_{\rm sol}$, we can choose $b_n$ and $u_n$ such that
\[
b_n\to b_{\rm sol},\qquad b_n>\kap,\qquad J_{b_n}'(u_n)=0,\qquad u_n\ne0.
\]
For all sufficiently large $n$, the parameters $b_n$ lie in a compact subinterval of $(\kap,\infty)$.
Applying Lemmas~\ref{lem:small} and \ref{lem:ps} as in the preceding proof, we have, up to a subsequence,
\[
r_*\le\norm{u_n}\le C,\qquad u_n\to u\text{ in }H,\qquad
J_{b_{\rm sol}}'(u)=0,\quad\norm{u}\ge r_*.
\]
For the supremum taken over positive solutions, we choose $u_n>0$ and argue in the same way. Then $u\ge0$,
$u\ne0$ and hence $u>0$ by Lemma~\ref{lem:positive}.
The proof is complete.
\end{proof}

The corollary leaves open whether the set of parameters admitting a nonzero solution is an interval and
whether there are exactly two positive solutions below its supremum. Under \eqref{eq:H}, the strict
inequality $b_{\rm sol}<\bn^*$ separates this supremum from the Nehari threshold.

\section*{Statements and Declarations}
%\noindent\textbf{Funding.} Supported by the National Key Research and Development Program of China (grant no. 2020YFA0714101).
%\medskip

\noindent\textbf{Conflicts of Interest.} The author declares that there is no conflict of interest.

\medskip\noindent\textbf{Data availability.} No datasets were generated or analysed in this theoretical study.

\medskip\noindent\textbf{Use of AI tools.} ChatGPT (OpenAI) was used to assist with mathematical derivations, proof drafting and language revision during the preparation of this manuscript.
% Competing interests: author statement still to be supplied before submission.
% No competing-interests declaration is inferred from the funding information.

% Local bibliography settings. The citation style in the text is unchanged.
\begingroup
\renewcommand{\baselinestretch}{1}
\fontfamily{ptm}\fontsize{9.5}{11.4}\selectfont
\renewcommand{\refname}{\sffamily\bfseries\fontsize{13}{15}\selectfont References}
\setlength{\labelsep}{.55em}
\makeatletter
\renewcommand{\@biblabel}[1]{#1.}
\makeatother

\endgroup

\end{document}